\documentclass[11pt,a4paper]{article}
\usepackage[T1]{fontenc}
\usepackage{lmodern}
\usepackage{microtype}
\usepackage[utf8]{inputenc}
\usepackage[left=2cm,right=2cm,top=2.5cm,bottom=2.5cm]{geometry}
\usepackage[reqno]{amsmath}
\usepackage{amssymb}
\usepackage{amsthm}
\usepackage{indentfirst}
\usepackage{mathrsfs}

\usepackage{tikz}
\usepackage{placeins}
\usepackage[colorlinks=true,linkcolor=blue,citecolor=blue,urlcolor=blue]{hyperref}
\theoremstyle{plain}
\newtheorem{theorem}{Theorem}[section]
\newtheorem{lemma}[theorem]{Lemma}
\newtheorem{proposition}[theorem]{Proposition}

\theoremstyle{definition}
\newtheorem{assumption}[theorem]{Assumption}
\newtheorem{definition}[theorem]{Definition}
\newtheorem{example}[theorem]{Example}

\theoremstyle{remark}
\newtheorem{remark}[theorem]{Remark}

\numberwithin{equation}{section}
\numberwithin{figure}{section}

\newcommand{\R}{\mathbb{R}}
\newcommand{\esssup}{\operatorname*{ess\,sup}}

\title{Sharp Fujita Criteria for Semilinear Heat Equations on Metric Graphs}

\author{Michael Ruzhansky, Berikbol T. Torebek, 
Zhipeng Yang\thanks{Corresponding author: yangzhipeng326@163.com.}}

\date{}

\begin{document}
\maketitle

\begin{abstract}
We study the semilinear heat equation $u_t=\Delta_\Gamma u+\varphi(t)f(u)$ on metric graphs with polynomial or exponential heat decay. In the polynomial case, we obtain a sharp integral criterion for blow-up from every nonzero nonnegative datum in $L^1(\Gamma)\cap L^\infty(\Gamma)$. In the exponential case, an integrability condition gives global solutions for a nontrivial order interval of initial data.


\end{abstract}

\section{Introduction and main results}\label{Sec1}

Let $\Gamma$ be a connected metric graph equipped with its path metric and one-dimensional Hausdorff measure, and let $\Delta_{\Gamma}$ be a self-adjoint graph Laplacian on $L^{2}(\Gamma)$, with the realizations specified in Section~\ref{Sec2}. We consider
\begin{equation}\label{eq1.1}
\begin{cases}
u_t(t,x)=\Delta_{\Gamma}u(t,x)+\varphi(t)f\bigl(u(t,x)\bigr), & t>0,\ x\in\Gamma,\\[0.3em]
u(0,x)=u_0(x)\ge0, & x\in\Gamma,
\end{cases}
\end{equation}
where $\varphi$ is nonnegative and locally integrable and $f$ is a nonnegative convex function with $f(0)=0<f(s)$ for $s>0$. We ask how the graph geometry and the growth of the reaction determine whether global solutions exist or every nonzero nonnegative initial datum leads to blow-up in finite time. 

The classical model is
\[
u_t=\Delta u+u^p\qquad\text{in }\R^N\times(0,\infty),\qquad p>1.
\]
Fujita \cite{Fujita1966} proved that all nontrivial nonnegative solutions blow up for $1<p<1+2/N$, whereas sufficiently small initial data bounded by a Gaussian generate global solutions for $p>1+2/N$. Hayakawa \cite{Hayakawa1973} treated the critical exponent in dimensions one and two, and Kobayashi, Sirao, and Tanaka \cite{KobayashiSiraoTanaka1977} and Weissler \cite{Weissler1981} established critical blow-up in arbitrary dimension. The critical value $p_F=1+2/N$ is also characterized by scaling: the transformation
\[
u_\lambda(t,x)=\lambda^{2/(p-1)}u(\lambda^2t,\lambda x), \qquad \|u_\lambda(0)\|_{L^1(\R^N)} =\lambda^{2/(p-1)-N}\|u_0\|_{L^1(\R^N)}
\]
preserves the initial mass precisely at $p=p_F$. The same exponent appears when the heat decay $t^{-N/2}$ is inserted into the reaction rate $u^{p-1}$:
\[
\int_1^\infty t^{-N(p-1)/2}\,dt<\infty \quad\Longleftrightarrow\quad p>1+\frac2N.
\]
Weissler \cite[Theorem~3(a)]{Weissler1981} gives a direct semigroup formulation: for nonnegative $u_0\in L^1(\R^N)\cap L^\infty(\R^N)$, the condition
\[
(p-1)\int_0^\infty \|e^{t\Delta}u_0\|_{L^\infty(\R^N)}^{p-1}\,dt<1
\]
is sufficient for global existence. For further developments of the Euclidean theory, see \cite{QuittnerSouplet2019}.

On spaces with a non-Euclidean geometry, the decay of the heat semigroup provides an analogue of the Euclidean scaling. Zhang \cite{Zhang1999} studied blow-up for nonlinear parabolic equations on Riemannian manifolds. Ruzhansky and Yessirkegenov \cite{RuzhanskyYessirkegenov2022} developed existence and nonexistence results on sub-Riemannian manifolds and determined the Fujita exponent on connected noncompact unimodular Lie groups of polynomial growth. If the volume of large balls grows like $r^D$, their exponent is $1+2/D$. Fujita-type nonexistence and blow-up results for the Rockland heat equation are also obtained by Yang \cite{Yang2021,Yang2023}. For homogeneous H\"ormander systems, Chatzakou, Kassymov, and Ruzhansky \cite{ChatzakouKassymovRuzhansky2026} obtain the analogous formula with the dimension of the homogeneous dilations. The corresponding heat kernel estimates follow from volume doubling, Poincar\'e inequalities and parabolic Harnack inequalities. For strongly local Dirichlet forms, their relation to Gaussian heat kernel bounds was established by Sturm \cite{Sturm1996}.

For a general convex reaction $f$, one considers the Osgood integral
\[
\int_a^\infty\frac{ds}{f(s)},\qquad a>0,
\]
which gives the blow-up time of the ordinary differential equation $y'=f(y)$, $y(0)=a$, when the integral is finite. Lenz, Schmidt, and Zimmermann \cite{LenzSchmidtZimmermann2023} combine this quantity with averages of the linear evolution to obtain blow-up criteria for convex sources and sub-Markovian semigroups. Their applications include manifolds, discrete graphs and metric measure spaces with a heat kernel. For reactions of the form $\varphi(t)f(u)$, the time coefficient must also be compared with the decay of the linear solution. Chatzakou, Kassymov, and Ruzhansky \cite{ChatzakouKassymovRuzhansky2024} study this problem on unimodular Lie groups. Under their growth assumptions on the reaction, the global existence argument on groups of polynomial volume growth of order $D$ leads to the condition
\[
\int_1^\infty\varphi(t)t^{D/2} f(\varepsilon t^{-D/2})\,dt<\infty \quad\text{for some }\varepsilon>0.
\]
They also introduce a scale minorant of $f$ to derive sufficient nonexistence criteria on Heisenberg groups, with matching necessary and sufficient conditions on $\mathbb H^1$. Criteria for time dependent reactions on discrete networks and bounded Euclidean domains were obtained by Chung and Hwang \cite{ChungHwang2022,ChungHwang2024}.

For mixed local and nonlocal diffusion on $\R^n$, Kumar and Torebek \cite{KumarTorebek2025} establish a necessary and sufficient integral criterion for $u_t+(-\Delta+(-\Delta)^\sigma)u=\varphi(t)f(u)$, $0<\sigma<1$, with a continuous nonnegative coefficient and convex reactions satisfying conditions on their scale minorant and majorant. The large-time heat decay $t^{-n/(2\sigma)}$ determines the weight in their criterion. Their results for power reactions \cite{KumarTorebek2026} also treat sign-changing initial data and additive spatial forcing.

Ruzhansky and Torebek \cite{RuzhanskyTorebek2026} obtain a sharp integral criterion and matching lifespan estimates for $u_t-\mathcal Lu=\varphi(t)u^p$, where $\mathcal L$ is a homogeneous H\"ormander sum of squares and $0\le\varphi\in L^1_{\mathrm{loc}}([0,\infty))$. If $Q$ is the homogeneous dimension, their criterion is determined by $\int_0^\infty\varphi(t)(1+t)^{-Q(p-1)/2}\,dt$. Their sharp lifespan estimates also apply to nonlinearities comparable to a power.

For metric graphs, the analytic realization of diffusion is determined by conditions at the vertices. Continuity and the Kirchhoff flux condition describe conservation at junctions, while Dirichlet vertices allow absorption; see \cite{BerkolaikoKuchment2013,Mugnolo2014}. The volume growth can have different exponents at small and large distances. For example, generalized star graphs and lattice cable systems satisfy, respectively,
\[
\mu(B(x,r))\asymp r \quad\text{and}\quad \mu(B(x,r))\asymp r^D\qquad (r\ge1),
\]
with $D$ equal to the dimension of the lattice in the second case. Haeseler \cite{HaeselerHK} develops the intrinsic metric, local functional inequalities and heat kernel estimates for Kirchhoff metric graphs. For complete Kirchhoff graphs satisfying global volume doubling and a global scale-invariant Poincar\'e inequality, the heat kernel satisfies
\[
p(t,x,x)\asymp\frac{1}{\mu(B(x,\sqrt t))}.
\]
Consequently, polynomial growth of order $D$ gives the decay $t^{-D/2}$ for large times, even though every edge is an interval.

Punzo and Tesei \cite{PunzoTesei2023} study
\[
u_t=\Delta u+h(t)|u|^{p-1}u
\]
on Dirichlet metric measure spaces, with applications to metric graphs and Riemannian manifolds. For generalized star graphs and graphs associated with Euclidean lattices, the results in \cite[Propositions~7.4--7.5]{PunzoTesei2023} identify the threshold
\[
p_F(q)=1+\frac{2(q+1)}D,\qquad h(t)=t^q,\quad q>-1,
\]
with blow-up below the threshold and global existence for suitable small data above it. Their subsequent work treats comparison, monotonicity and the formulation of parabolic problems on metric graphs \cite{PunzoTesei2025Monotonicity,PunzoTesei2025Parabolic}. For weighted discrete graphs, Grillo, Meglioli, and Punzo \cite{GrilloMeglioliPunzo2026} study blow-up and global existence, and Punzo and Sacco \cite{PunzoSacco2026} consider time dependent sources. Liu, Lin, and Zhang \cite{LiuLinZhang2026} study nonexistence for parabolic and hyperbolic inequalities on metric graphs with an operator that includes both vertex and edge contributions.

Meglioli and Punzo \cite{MeglioliPunzo2026} develop semigroup criteria on metric measure spaces for reactions with continuous positive time dependent coefficients. Their results include a blow-up test for convex reactions satisfying the Osgood condition, depending on the linear evolution of the initial datum, critical Fujita blow-up for autonomous power reactions under conservativity and heat kernel assumptions, and sufficient global existence conditions for polynomial or exponential heat decay. Their global construction applies to locally Lipschitz reactions without convexity or monotonicity assumptions.

Here we establish a sharp integral criterion on metric graphs for general convex reactions satisfying a scale-minorant Osgood condition and nonnegative locally integrable time coefficients. For $D>0$, set
\[
I_D(\varepsilon):=\int_1^\infty\varphi(t)\,t^{D/2}f(\varepsilon t^{-D/2})\,dt, \qquad \varepsilon>0.
\]
Under the geometric hypotheses below, divergence of $I_D(\varepsilon)$ for every $\varepsilon>0$ is equivalent to finite-time blow-up from every nonzero nonnegative datum in $L^1(\Gamma)\cap L^\infty(\Gamma)$. This includes the critical cases for time dependent coefficients.

Write $d$ and $\mu$ for the path metric and one-dimensional Hausdorff measure on $\Gamma$. We take $\Delta_\Gamma$ to be nonpositive and write $\mathcal D_{\mathrm{loc}}(\mathcal E)$ for the local domain of its Dirichlet form $\mathcal E$. The standard Kirchhoff realization and realizations with mixed Kirchhoff and Dirichlet conditions are described in Section~\ref{Sec2}. The semigroup $(e^{t\Delta_\Gamma})_{t\ge0}$ is assumed to be positive and sub-Markovian, contractive on $L^{1}(\Gamma)$ and $L^{\infty}(\Gamma)$, and strongly continuous on $L^{1}(\Gamma)$. These conditions will be called the \emph{standing semigroup assumptions}.

For the scalar reduction, we use the \emph{scale minorant} from \cite{ChatzakouKassymovRuzhansky2024}:
\[
f_{m}(v) :=\inf_{\alpha\in(0,1)}\frac{f(\alpha v)}{f(\alpha)}, \qquad v\ge0.
\]
The blow-up argument uses the additional integrability condition on $f_m$ in Assumption~\ref{Ass1.1}(ii).

\begin{assumption}
\label{Ass1.1}
\begin{itemize}
\item[(i)] The coefficient satisfies
\[
0\le\varphi\in L^{1}_{\mathrm{loc}}([0,\infty)).
\]
The function $f:[0,\infty)\to[0,\infty)$ is finite and convex,
\[
f(0)=0, \qquad f(v)>0\quad\text{for }v>0.
\]
\item[(ii)] The scale minorant satisfies
\begin{equation}\label{eq1.2}
\int_{1}^{\infty}\frac{dv}{f_{m}(v)}<\infty.
\end{equation}
\end{itemize}
\end{assumption}

Condition~\eqref{eq1.2} is an Osgood condition on the scale minorant. It is stronger than the ordinary condition $\int_1^\infty dv/f(v)<\infty$, since $f_m(v)\le f(v/2)/f(1/2)$. The converse fails even for the convex reaction $f(v)=v+v^2$. In this case,
\[
\int_1^\infty\frac{dv}{v+v^2}=\log 2<\infty, \qquad f_m(v)=\inf_{0<\alpha<1}v\frac{1+\alpha v}{1+\alpha}=v \quad(v\ge1),
\]
so $\int_1^\infty dv/f_m(v)=\infty$.

Convexity and $f(0)=0$ imply that $f$ is continuous, locally Lipschitz, and nondecreasing, and that $v\mapsto f(v)/v$ is nondecreasing on $(0,\infty)$; see Lemma~\ref{Lem2.21}.

\begin{remark}\label{Rem1.2}
The coefficient condition in Assumption~\ref{Ass1.1}(i) includes the weights
\[
\varphi(t)\equiv1,\qquad \varphi(t)=t^q\ \ (q>-1),\qquad \varphi(t)=e^{\alpha t}\ \ (\alpha\ge0).
\]
When $-1<q<0$, the value at $t=0$ is immaterial. For any of these weights, both parts of Assumption~\ref{Ass1.1} hold with $f(v)=v^p$, $p>1$, for which $f_m(v)=v^p$, and with finite positive sums of powers $f(v)=\sum_{j=1}^m a_j v^{p_j}$ such that $a_j>0$ and $1<p_1\le\cdots\le p_m$. Indeed, for $v\ge1$ and $0<\alpha<1$,
\[
\frac{f(\alpha v)}{f(\alpha)} =\frac{\sum_{j=1}^m a_j\alpha^{p_j}v^{p_j}} {\sum_{j=1}^m a_j\alpha^{p_j}} \ge v^{p_1}.
\]
Hence $f_m(v)\ge v^{p_1}$ for $v\ge1$, and $\int_1^\infty dv/f_m(v)\le1/(p_1-1)<\infty$.
\end{remark}

The polynomial criterion uses the following geometric hypothesis. Section~\ref{Sec2} verifies it for our graph examples and derives the corresponding heat kernel estimates.

\begin{assumption}\label{Ass1.3}
The graph $\Gamma$ is connected, locally finite, and complete, and it carries the standard Kirchhoff realization with no killing. There are constants $C_{\mathrm{VD}},C_{\mathrm P}>0$, $\Lambda_{\mathrm P}\ge1$, $v_{-},v_{+}>0$, $R_{0}>0$, and $D>0$ such that the following conditions hold:
\begin{itemize}
\item[(i)] global volume doubling holds,
\[
\mu(B(x,2r))\le C_{\mathrm{VD}}\mu(B(x,r)), \qquad x\in\Gamma,\ r>0;
\]
\item[(ii)] the global scale-invariant $L^{2}$-Poincar\'e inequality holds for every $x\in\Gamma$, $r>0$, and $h\in\mathcal D_{\mathrm{loc}}(\mathcal E)$,
\[
\int_{B(x,r)}|h-h_{B(x,r)}|^{2}\,d\mu \le C_{\mathrm P}r^{2} \int_{B(x,\Lambda_{\mathrm P}r)}|h'|^{2}\,d\mu,
\]
where $h_{B}=\mu(B)^{-1}\int_B h\,d\mu$;
\item[(iii)] uniform polynomial growth holds for large radii,
\[
v_{-}r^{D}\le\mu(B(x,r))\le v_{+}r^{D}, \qquad x\in\Gamma,\ r\ge R_{0}.
\]
\end{itemize}
\end{assumption}

Under Assumption~\ref{Ass1.3}, Proposition~\ref{Prop2.14} gives constants $C_U>0$ and $T_U\ge1$ such that
\begin{equation}\label{eq1.3}
\|e^{t\Delta_{\Gamma}}w\|_{L^{\infty}(\Gamma)} \le C_{U}t^{-D/2}\|w\|_{L^{1}(\Gamma)}, \qquad t\ge T_{U},\quad w\in L^{1}(\Gamma).
\end{equation}

Recall that
\[
I_D(\varepsilon):=\int_1^\infty\varphi(t)\,t^{D/2}f(\varepsilon t^{-D/2})\,dt, \qquad \varepsilon>0.
\]

\begin{theorem}\label{Thm1.4}
Let $D>0$ and let Assumption~\ref{Ass1.1}(i) hold.
\begin{itemize}
\item[(i)] Under the standing semigroup assumptions and \eqref{eq1.3}, if $I_D(\varepsilon)<\infty$ for some $\varepsilon>0$, there exist a nonzero $0\le w\in L^1(\Gamma)\cap L^\infty(\Gamma)$ and $\lambda>0$ such that every $0\le u_0\le\lambda w$ has a unique global nonnegative mild solution.
\item[(ii)] If $\Gamma$ satisfies Assumption~\ref{Ass1.3} with this $D$ and Assumption~\ref{Ass1.1}(ii) holds, then the following statements are equivalent:
\begin{itemize}
\item[(a)] $I_D(\varepsilon)=\infty$ for every $\varepsilon>0$.
\item[(b)] No nonzero nonnegative datum in $L^1(\Gamma)\cap L^\infty(\Gamma)$ admits a global mild solution.
\item[(c)] For every such datum, its unique maximal solution satisfies
\[
T_{\max}<\infty, \qquad \lim_{t\uparrow T_{\max}}\|u(t)\|_{L^\infty(\Gamma)}=\infty.
\]
\end{itemize}
\end{itemize}
\end{theorem}

The initial data in part~(i) form the order interval
\[
[0,\lambda w]:=\{u_0\in L^1(\Gamma)\cap L^\infty(\Gamma):0\le u_0\le\lambda w\text{ almost everywhere}\}.
\]
This interval contains nonzero functions because $w\not\equiv0$ and $\lambda>0$.

By Propositions~\ref{Prop2.10} and~\ref{Prop2.11}, Assumption~\ref{Ass1.3} holds for every $\Gamma\in\mathscr G_D$ (Definition~\ref{Def2.6}) and for generalized star graphs with $D=1$.

\begin{remark}\label{Rem1.5}
Under Assumption~\ref{Ass1.3}, let $\varphi(t)=t^q$, $q>-1$, and $f(u)=u^p$, $p>1$. Then
\[
I_D(\varepsilon)=\varepsilon^p\int_1^\infty t^{q-D(p-1)/2}\,dt, \qquad p_F(q)=1+\frac{2(q+1)}D.
\]
Theorem~\ref{Thm1.4} gives blow-up in finite time from every nonzero nonnegative datum in $L^1(\Gamma)\cap L^\infty(\Gamma)$ when $1<p\le p_F(q)$, and global solutions for a nontrivial order interval of data when $p>p_F(q)$. At equality the integrand is $\varepsilon^p/t$. In particular, for $\varphi\equiv1$, the Fujita exponent on generalized star graphs is $p_F=3$.

At the critical power, take
\[
\varphi(t)=(1+t)^q[\log(e+t)]^{-\beta}, \qquad q>-1,\quad\beta\in\R, \qquad f(u)=u^{p_F(q)}.
\]
The integrand defining $I_D(\varepsilon)$ is asymptotic to $\varepsilon^{p_F(q)}/[t(\log t)^\beta]$ as $t\to\infty$. Thus $\beta\le1$ gives blow-up in finite time from every nonzero nonnegative datum in $L^1(\Gamma)\cap L^\infty(\Gamma)$, whereas $\beta>1$ gives global solutions for a nontrivial order interval of data.
\end{remark}

In the exponential case, we assume that there are constants $\omega>0$, $C_*>0$, and $T_E\ge1$ such that
\begin{equation}\label{eq1.4}
\|e^{t\Delta_{\Gamma}}w\|_{L^{\infty}(\Gamma)} \le C_{*}e^{-\omega t}\|w\|_{L^{1}(\Gamma)}, \qquad t\ge T_{E},\ w\in L^{1}(\Gamma).
\end{equation}
\begin{theorem}\label{Thm1.6}
Suppose that the standing semigroup assumptions hold and that the heat semigroup satisfies \eqref{eq1.4} for some $\omega>0$, $C_*>0$, and $T_E\ge1$. Let $f$ and $\varphi$ satisfy Assumption~\ref{Ass1.1}(i). Assume that there exists $\varepsilon>0$ such that
\begin{equation}\label{eq1.5}
\int_{1}^{\infty}\varphi(t)e^{\omega t} f\big(\varepsilon e^{-\omega t}\big)\,dt<\infty.
\end{equation}
Then there exist a nonzero function $0\le w_{\varepsilon}\in L^{1}(\Gamma)\cap L^{\infty}(\Gamma)$ and a constant $\lambda_{\varepsilon}>0$ such that every $0\le u_{0}\le\lambda_{\varepsilon}w_{\varepsilon}$ has a unique global nonnegative mild solution.

Suppose additionally that there exist $p>1$, $\delta_{0}>0$, and $C_{p}>0$ such that
\begin{equation}\label{eq1.6}
f(v)\le C_{p}v^{p}, \qquad 0\le v\le\delta_{0}.
\end{equation}
If
\begin{equation}\label{eq1.7}
\int_{1}^{\infty}\varphi(t)e^{-(p-1)\omega t}\,dt<\infty,
\end{equation}
then there exist a nonzero $0\le w\in L^1(\Gamma)\cap L^\infty(\Gamma)$ and $\lambda>0$ such that every $0\le u_0\le\lambda w$ has a global nonnegative mild solution. If $\varphi\equiv1$ and $f(v)=v^p$, this conclusion holds for every $p>1$.
\end{theorem}

Estimate~\eqref{eq1.4} holds on compact metric graphs with a nonempty set of Dirichlet vertices \cite{Mugnolo2014,BerkolaikoKuchment2013} and on regular metric trees with unit edge lengths and vertex degree at least three \cite{KostenkoNicolussi2019,HaeselerHK}; see Examples~\ref{Ex2.18} and~\ref{Ex2.19}. A positive spectral bottom and an ultracontractive estimate at one fixed time provide a sufficient condition; see Proposition~\ref{Prop2.17}.

The proof combines heat semigroup estimates with the scale minorant argument of \cite{ChatzakouKassymovRuzhansky2024}. For global existence, Proposition~\ref{Prop3.1} uses the monotonicity of $f(v)/v$ to construct a supersolution from the linear heat evolution whenever
\[
\int_0^\infty\varphi(t) \frac{f\bigl(\|e^{t\Delta_\Gamma}w\|_{L^\infty(\Gamma)}\bigr)} {\|e^{t\Delta_\Gamma}w\|_{L^\infty(\Gamma)}}\,dt<\infty
\]
for some nonzero $0\le w\in L^1(\Gamma)\cap L^\infty(\Gamma)$. For the blow-up implication, Proposition~\ref{Prop2.14} derives the relative comparison
\[
p(2t-s,x,y)\ge\kappa\left(\frac{s}{t}\right)^{D/2}p(s,x,y), \qquad t\ge s\ge T_R,\quad x,y\in\Gamma,
\]
from the geometric hypotheses. If a nonzero datum had a global solution, then, for a suitable $x_0$, the quantity $Y(t)=t^{D/2}(e^{t\Delta_\Gamma}u(t))(x_0)$ would satisfy
\[
Y(t)\ge c_0+\kappa\int_T^t s^{D/2}\varphi(s)f(s^{-D/2}Y(s))\,ds, \qquad t\ge T,
\]
where $c_0>0$. The right-hand side is locally absolutely continuous. Its derivative and the scale minorant reduce the argument to the scalar Osgood inequality in Lemma~\ref{Lem2.23}. The factor $s^{D/2}$ also occurs in the global existence condition, so both implications give the same integral criterion, including the borderline cases.

Section~\ref{Sec2} describes the graph examples and establishes the heat kernel estimates for the two decay regimes. Section~\ref{Sec3} proves the abstract global existence criterion and its polynomial and exponential specializations. Section~\ref{Sec4} proves the sharp polynomial criterion.

\section{Preliminaries on metric graphs and heat kernels}\label{Sec2}

\subsection{Laplacians and heat kernels}

We use the standard analytic setting for metric graphs; see \cite{BerkolaikoKuchment2013,Mugnolo2014}.

\begin{definition}\label{Def2.1}
For each edge $e$, choose $0<\ell_e\le\infty$ and let
\[
I_e=
\begin{cases}
[0,\ell_e], & \ell_e<\infty,\\
[0,\infty), & \ell_e=\infty,
\end{cases}
\qquad \partial_{\!f}I_e=
\begin{cases}
\{0,\ell_e\}, & \ell_e<\infty,\\
\{0\}, & \ell_e=\infty.
\end{cases}
\]
A \emph{metric graph} $(\Gamma,\mu)$ is a connected Hausdorff quotient of the disjoint union $\bigsqcup_e I_e$, obtained by identifying only points in $\bigsqcup_e\partial_{\!f}I_e$. The images of these finite endpoints are the vertices, and the images of $I_e\setminus\partial_{\!f}I_e$ are the open edge interiors. We write $\mathbb V(\Gamma)$ and $\mathbb E(\Gamma)$ for the vertex and edge sets. We assume that the graph has at least one edge. Loops and parallel edges are allowed.

If $q_e:I_e\to\Gamma$ is the quotient map and $v\in\mathbb V(\Gamma)$, define the set of \emph{edge incidences} at $v$ by
\[
\mathcal I(v) :=\{(e,\xi):\xi\in\partial_{\!f}I_e,\ q_e(\xi)=v\}.
\]
Thus the two endpoints of a loop give two distinct elements of $\mathcal I(v)$, and we set $\deg(v):=\#\mathcal I(v)$. The graph is equipped with the induced path metric $d$ and the one-dimensional Hausdorff measure $\mu$.
\end{definition}

We use the complex $L^2$ inner product, linear in the first variable. Initial data and solutions of \eqref{eq1.1} are real-valued and nonnegative.

\begin{definition}\label{Def2.2}
Assume that $\Gamma$ is locally finite. Let $V_{D}\subset\mathbb{V}(\Gamma)$ be a possibly empty set of absorbing vertices and put $\Gamma^{\circ}:=\Gamma\setminus V_D$. We identify functions on $\Gamma^{\circ}$ with their extensions by zero to $\Gamma$; since vertices have zero measure, this also canonically identifies $L^{2}(\Gamma^{\circ})$ with $L^{2}(\Gamma)$. Let $W^{1,2}(\Gamma)$ consist of continuous functions with $u_e\in H^{1}(I_e)$ and $\sum_e\|u_e\|_{H^1(I_e)}^2<\infty$. On
\[
\mathcal D_0 :=C_c(\Gamma^{\circ})\cap W^{1,2}(\Gamma)
\]
define the form
\[
\mathcal E_0(u,v) =\sum_{e\in\mathbb E(\Gamma)} \int_{I_e}u'_e(x)\overline{v'_e(x)}\,dx.
\]
We assume that $\mathcal E_0$ is closable in $L^{2}(\Gamma)$ and that the closure $(\mathcal E,\mathcal D(\mathcal E))$, where
\[
\mathcal D(\mathcal E) =\overline{\mathcal D_0}^{\,\mathcal E_1}, \qquad \mathcal E_1(u,u)=\mathcal E(u,u)+\|u\|_2^2,
\]
is a regular, symmetric, strongly local Markovian form on $\Gamma^{\circ}$. All concrete realizations considered below satisfy this condition. Denote the associated nonnegative self-adjoint operator by $-\Delta_{\Gamma}$. Thus
\[
\mathcal E(u,v)=\langle-\Delta_{\Gamma}u,v\rangle_{L^{2}(\Gamma)} \qquad (u\in\mathcal D(\Delta_{\Gamma}),\ v\in\mathcal D(\mathcal E)).
\]
On every edge, $\Delta_{\Gamma}u=u''$. In the complete standard Kirchhoff realization used in the polynomial theorem, one has $V_D=\varnothing$, and the operator domain consists of functions $u\in\mathcal D(\mathcal E)$ whose edge restrictions belong to $H^2$, for which $(u_e'')_e\in L^2(\Gamma)$, and which satisfy the Kirchhoff flux condition below. For an incidence $(e,\xi)\in\mathcal I(v)$, using the coordinate on $I_e$, set
\[
\partial_{\nu(e,\xi)}u_e(v) :=
\begin{cases}
-u'_e(0+), & \xi=0,\\
u'_e(\ell_e-), & \xi=\ell_e<\infty.
\end{cases}
\]
The Kirchhoff flux condition is
\[
\sum_{(e,\xi)\in\mathcal I(v)} \partial_{\nu(e,\xi)}u_e(v)=0, \qquad v\in\mathbb V(\Gamma).
\]
In particular, a loop based at $v$ contributes once through each of its two endpoint incidences. For general infinite or incomplete graphs, $\Delta_\Gamma$ denotes the generator of the closed form; see \cite{Mugnolo2014,KMN2022}. The pair $(\Gamma,\Delta_{\Gamma})$ is often called a \emph{quantum graph} \cite{BerkolaikoKuchment2013}; we speak of the metric graph $\Gamma$ and specify the realization of $\Delta_\Gamma$ when needed.
\end{definition}

\begin{lemma}\label{Lem2.3}
Let $\Gamma$ be a metric graph with a Laplacian $\Delta_\Gamma$ as in Definition~\ref{Def2.2}. Then the following statements hold:
\begin{itemize}
\item[(i)] $\Delta_{\Gamma}$ generates a strongly continuous contraction semigroup $(e^{t\Delta_{\Gamma}})_{t\ge0}$ on $L^{2}(\Gamma)$, which extends consistently to a positive contraction semigroup on $L^{p}(\Gamma)$ for every $1\le p\le\infty$, and is strongly continuous for $1\le p<\infty$.
\item[(ii)] If the semigroup admits a compatible measurable nonnegative kernel, the kernel may be chosen symmetric and sub-Markovian. If the realization is stochastically complete, the kernel is conservative.
\end{itemize}
\end{lemma}

\begin{proof}
The claims are standard consequences of Dirichlet form theory on metric graphs; see, for instance, \cite[Chapters~4, 6 and~7]{Mugnolo2014}. Since $(\mathcal{E},\mathcal{D}(\mathcal{E}))$ is densely defined, closed, symmetric and Markovian, the associated self-adjoint operator $\Delta_{\Gamma}$ generates a symmetric sub-Markovian semigroup on $L^{2}(\Gamma)$. Positivity and contractivity on $L^{\infty}$ yield, by duality and interpolation, consistent positive contractions on all $L^{p}(\Gamma)$, $1\le p\le\infty$.

If a kernel representation exists, self-adjointness gives symmetry and the sub-Markovian property gives the mass bound. Stochastic completeness gives equality in that bound. The continuous kernels used below follow from the global Harnack and Gaussian theory.
\end{proof}

For pointwise arguments, we fix a kernel satisfying the following conditions.

\begin{definition}
\label{Def2.4}
A \emph{heat kernel} of the semigroup $(e^{t\Delta_\Gamma})_{t\ge0}$ is a jointly measurable function $p:(0,\infty)\times\Gamma\times\Gamma\to[0,\infty)$, symmetric in its spatial variables, with the following properties:
\begin{itemize}
\item[(i)] for every $t>0$, $x\in\Gamma$, and every $g\in L^{1}(\Gamma)\cap L^{\infty}(\Gamma)$, the integral below is absolutely convergent and
\[
(e^{t\Delta_{\Gamma}}g)(x) =\int_{\Gamma}p(t,x,y)g(y)\,d\mu(y);
\]
\item[(ii)] for every $s,t>0$ and $x,y\in\Gamma$,
\[
p(t+s,x,y) =\int_{\Gamma}p(t,x,z)p(s,z,y)\,d\mu(z);
\]
\item[(iii)] for every $t>0$ and $x\in\Gamma$,
\[
\int_{\Gamma}p(t,x,y)\,d\mu(y)\le1.
\]
\end{itemize}
In (i), the integral defines the chosen pointwise representative of $e^{t\Delta_\Gamma}g$. All pointwise values used in the sharp polynomial argument are taken with respect to this fixed version. The continuous heat kernels arising under Assumption~\ref{Ass1.3} satisfy these properties.
\end{definition}

The representation in Definition~\ref{Def2.4}(i) extends to every $g\in L^1(\Gamma)$, with absolute convergence and equality for almost every $x\in\Gamma$. For $g\ge0$, set $g_n=g\wedge n$. Then $g_n\in L^1(\Gamma)\cap L^\infty(\Gamma)$, $g_n\to g$ in $L^1(\Gamma)$, and contractivity on $L^1$ gives
\[
e^{t\Delta_\Gamma}g_n\longrightarrow e^{t\Delta_\Gamma}g \qquad\text{in }L^1(\Gamma).
\]
On the other hand, monotone convergence gives
\[
\int_\Gamma p(t,x,y)g_n(y)\,d\mu(y) \to \int_\Gamma p(t,x,y)g(y)\,d\mu(y).
\]
After passing to a subsequence, the preceding convergence in $L^1$ is also pointwise almost everywhere. Comparison with the monotone limit therefore shows that the latter is finite for almost every $x$ and represents $e^{t\Delta_\Gamma}g$. Applying this argument to $|g|$, and then to the positive and negative parts of $g$, proves the assertion for real-valued $g\in L^1(\Gamma)$. The complex-valued case follows by treating the real and imaginary parts separately. Under Assumption~\ref{Ass1.3}, the Gaussian upper bound makes these integrals finite for every $x\in\Gamma$.

\subsection{Metric graphs with polynomial volume growth}

The following geometric conditions yield Gaussian heat kernel estimates with decay governed by the volume growth at large radii.

\begin{definition}\label{Def2.5}
Let $\Gamma$ be a metric graph with a Laplacian $\Delta_\Gamma$ as in Definition~\ref{Def2.2}. We say that $\Gamma$ has \emph{bounded geometry} if the following conditions hold:
\begin{itemize}
\item[(i)] The vertex degree is uniformly bounded:
\[
\deg(v)\le d_{*}<\infty \qquad\text{for all }v\in\mathbb{V}(\Gamma).
\]
\item[(ii)] There exists $\ell_{\min}>0$ such that every finite edge has length at least $\ell_{\min}$, that is
\[
0<\ell_{\min}\le \ell_{e} \qquad\text{whenever } \ell_{e}<\infty.
\]
\end{itemize}
\end{definition}

Bounded geometry gives the local uniformity used in the examples, while the additional volume doubling and Poincar\'e conditions in Assumption~\ref{Ass1.3} yield the global estimates.

The following class satisfies Assumption~\ref{Ass1.3}.

\begin{definition}
\label{Def2.6}
Let $D\ge1$. We write $\Gamma\in\mathscr G_D$ if $\Gamma$ is the cable system of a connected, locally finite combinatorial multigraph (loops and parallel edges are allowed) and the following conditions hold:
\begin{itemize}
\item[(i)] the metric edge lengths satisfy
\[
0<\ell_-\le \ell_e\le \ell_+<\infty;
\]
\item[(ii)] a finitely generated group $G$ acts properly and cocompactly on $\Gamma$ by graph automorphisms that preserve edge lengths;
\item[(iii)] for one, and hence every, finite generating set $S$ of $G$, there are $a_-,a_+>0$ such that
\[
a_-r^D\le \#\{g\in G:\ |g|_S\le r\} \le a_+r^D, \qquad r\ge1.
\]
\end{itemize}
The graph is equipped with the standard Kirchhoff Laplacian. We call these graphs \emph{polynomially homogeneous cable systems} and call $D$ their \emph{homogeneous growth degree}.
\end{definition}

\begin{example}\label{Ex2.7}
The cable system of a Cayley graph of any infinite finitely generated group of polynomial growth belongs to $\mathscr G_D$, where $D$ is the growth degree of the group. More generally, Definition~\ref{Def2.6} allows finitely many vertex and edge types in a compact quotient, with invariant edge lengths bounded above and below.

A basic example is the equilateral square lattice cable system. The translation action of $\mathbb Z^2$ is proper and cocompact, the quotient is finite, and $\#B_{\mathbb Z^2}(0,r)\asymp r^2$. Hence this graph belongs to $\mathscr G_2$. Here $A\asymp B$ means $cB\le A\le CB$ for positive constants independent of the displayed variables.

The square lattice cable system is shown in Figure~\ref{Fig2.1}(a).

\end{example}

\begin{example}\label{Ex2.8}
Consider the triangular lattice graph in the plane: its vertices are the points of the form
\[
(i + \frac{1}{2}j,\ \frac{\sqrt{3}}{2}j), \qquad i,j\in\mathbb{Z},
\]
and two vertices are connected by an edge if their Euclidean distance is equal to $1$. Associate to each combinatorial edge a metric edge of length $1$, and denote by $\Gamma$ the resulting metric graph equipped with the standard Kirchhoff Laplacian.

The translation action of $\mathbb Z^2$ is proper and cocompact, there are finitely many vertex and edge types in the quotient, and all edges have length $1$. Therefore $\Gamma\in\mathscr G_2$. In particular,
\[
\mu\big(B(x,r)\big)\asymp r^{2} \qquad\text{as }r\to\infty
\]
uniformly in $x\in\Gamma$.

Figure~\ref{Fig2.1}(b) shows a finite portion of the triangular lattice. In both panels, dashed segments indicate the continuation of the infinite graph, and all vertices carry Kirchhoff conditions.

\begin{figure}[htbp]
\centering
\begin{minipage}{0.48\textwidth}
\centering
\begin{tikzpicture}[x=0.68cm,y=0.68cm,line width=0.55pt,
  line cap=round,continuation/.style={dash pattern=on 1.4pt off 1.8pt}]
\path[use as bounding box] (-3.65,-3.05) rectangle (3.65,2.65);
\foreach \i in {-2,...,1}{
  \foreach \j in {-2,...,2}{\draw (\i,\j)--(\i+1,\j);}}
\foreach \i in {-2,...,2}{
  \foreach \j in {-2,...,1}{\draw (\i,\j)--(\i,\j+1);}}
\foreach \i in {-2,...,2}{
  \draw[continuation] (\i,-2)--(\i,-2.55);
  \draw[continuation] (\i,2)--(\i,2.55);
  \draw[continuation] (-2,\i)--(-2.55,\i);
  \draw[continuation] (2,\i)--(2.55,\i);}
\foreach \i in {-2,...,2}{
  \foreach \j in {-2,...,2}{\fill (\i,\j) circle (1.35pt);}}
\node[font=\small] at (0,-2.95) {(a) Square lattice};
\end{tikzpicture}
\end{minipage}\hfill
\begin{minipage}{0.48\textwidth}
\centering
\begin{tikzpicture}[x=0.68cm,y=0.68cm,line width=0.55pt,
  line cap=round,continuation/.style={dash pattern=on 1.4pt off 1.8pt}]
\path[use as bounding box] (-3.65,-3.05) rectangle (3.65,2.65);
\foreach \i in {-2,...,2}{
  \foreach \j in {-2,...,2}{
    \coordinate (p\i\j) at ({\i+\j/2},{sqrt(3)*\j/2});
    \foreach \di/\dj in {1/0,0/1,-1/1}{
      \pgfmathtruncatemacro{\ni}{\i+\di}
      \pgfmathtruncatemacro{\nj}{\j+\dj}
      \ifnum\ni>-3\relax\ifnum\ni<3\relax
      \ifnum\nj>-3\relax\ifnum\nj<3\relax
        \draw ({\i+\j/2},{sqrt(3)*\j/2})
           -- ({\ni+\nj/2},{sqrt(3)*\nj/2});
      \fi\fi\fi\fi
    }
    \foreach \di/\dj in {1/0,-1/0,0/1,0/-1,-1/1,1/-1}{
      \pgfmathtruncatemacro{\ni}{\i+\di}
      \pgfmathtruncatemacro{\nj}{\j+\dj}
      \pgfmathtruncatemacro{\outside}{max(abs(\ni),abs(\nj))>2}
      \ifnum\outside=1\relax
        \draw[continuation] ({\i+\j/2},{sqrt(3)*\j/2})
          -- ({\i+\j/2+0.55*(\di+\dj/2)},
              {sqrt(3)*(\j+0.55*\dj)/2});
      \fi
    }
  }
}
\foreach \i in {-2,...,2}{
  \foreach \j in {-2,...,2}{
    \fill ({\i+\j/2},{sqrt(3)*\j/2}) circle (1.35pt);}}
\node[font=\small] at (0,-2.95) {(b) Triangular lattice};
\end{tikzpicture}
\end{minipage}
\caption{Finite portions of the square and triangular lattice metric graphs. Dashed segments indicate continuation; all metric edges have length $1$. Both infinite graphs have effective dimension $D=2$.}
\label{Fig2.1}
\end{figure}
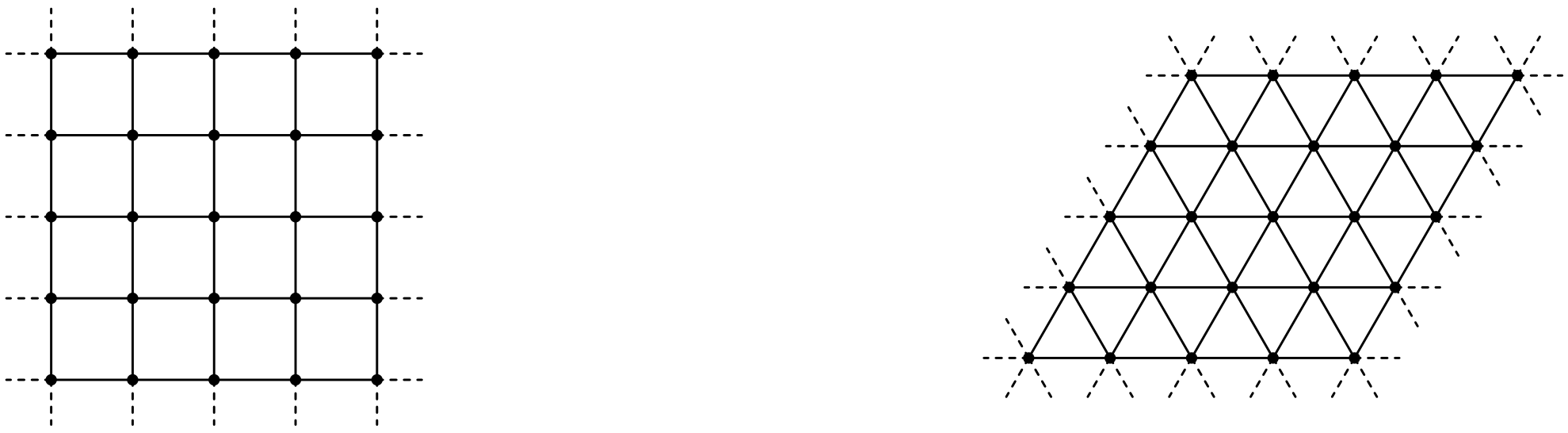
\end{example}

\begin{example}\label{Ex2.9}
Let $K$ be a finite connected compact metric graph, possibly reduced to a single vertex, and let $k\ge1$. Choose vertices $v_{1},\dots,v_{k}$ in $K$, with repetitions allowed. Attach a half-line $[0,\infty)$ at each $v_j$ by identifying its endpoint with $v_j$, and impose Kirchhoff conditions at all vertices of the resulting graph. The metric graph $\Gamma$ obtained in this way is called a \emph{generalized star graph} with $k$ rays attached to the compact core $K$. If $K$ is a single vertex, this is the \emph{standard $k$-star graph}.

The graph has bounded geometry: vertex degrees are uniformly bounded and all finite edges belong to $K$. Away from the core, the graph is a finite union of half-lines, so
\[
\mu\big(B(x,r)\big)\asymp r \qquad\text{as }r\to\infty,
\]
uniformly in $x\in\Gamma$. Hence generalized star graphs have polynomial volume growth of order $D=1$.

Figure~\ref{Fig2.2} shows a generalized star graph with a triangular core and three half-lines. All vertices carry Kirchhoff conditions.

\begin{figure}[htbp]
\centering
\begin{tikzpicture}[line width=0.6pt,line cap=round,
  continuation/.style={dash pattern=on 2pt off 2pt,->}]
\coordinate (A) at (-0.70,0);
\coordinate (B) at (0.35,0.61);
\coordinate (C) at (0.35,-0.61);
\draw (A)--(B)--(C)--cycle;
\draw (A)--(-1.80,0);
\draw[continuation] (-1.80,0)--(-2.60,0);
\draw (B)--(1.30,1.16);
\draw[continuation] (1.30,1.16)--(1.99,1.56);
\draw (C)--(1.30,-1.16);
\draw[continuation] (1.30,-1.16)--(1.99,-1.56);
\foreach \v in {A,B,C}{\fill (\v) circle (1.7pt);}
\node[font=\small] at (0,0) {$K$};
\end{tikzpicture}
\caption{A generalized star graph with a triangular compact core $K$ and three half-lines. Dashed ends indicate continuation to infinity. The effective dimension is $D=1$.}
\label{Fig2.2}
\end{figure}
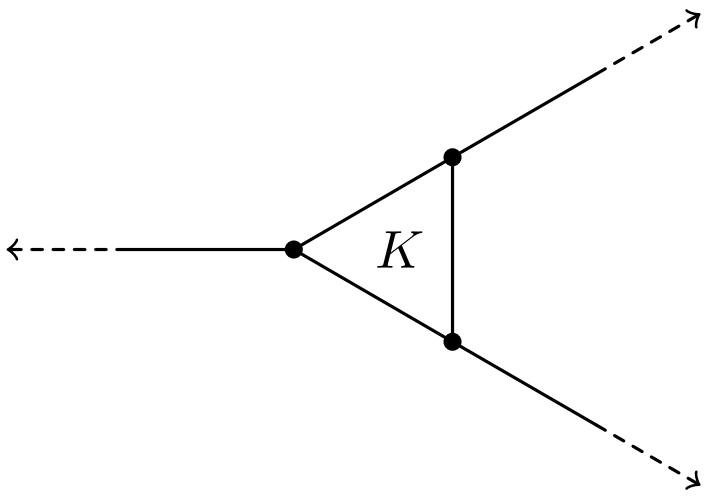
\end{example}

\FloatBarrier
We verify Assumption~\ref{Ass1.3} for these graph classes and derive the corresponding heat kernel estimates.

\begin{proposition}
\label{Prop2.10}
Every $\Gamma\in\mathscr G_D$ satisfies Assumption~\ref{Ass1.3} with effective dimension $D$.
\end{proposition}

\begin{proof}
Let $G$ be the group in Definition~\ref{Def2.6}. The lower bound on edge lengths and local finiteness make $\Gamma$ a proper geodesic space, hence complete. Cocompactness leaves finitely many vertex and edge orbits, so vertex degrees are uniformly bounded and local metric models are finite in number.

By the Milnor--\v{S}varc lemma, an orbit map from a Cayley graph of $G$ to $\Gamma$ is a quasi-isometry. The finite cell types and the bounds $\ell_-\le\ell_e\le\ell_+$ give a uniform comparison between metric balls in $\Gamma$ and word metric balls in $G$. The growth assumption therefore gives $v_-,v_+,R_0>0$ such that
\[
v_-r^D\le \mu(B(x,r))\le v_+r^D, \qquad x\in\Gamma,\quad r\ge R_0.
\]
This yields doubling at large radii. At bounded radii, doubling follows from the lower edge length, the degree bound, and the finite local metric models. Hence global volume doubling holds.

For a polytopal structure equivariant under $G$, subdivide each edge $I_e=[0,\ell_e]$ at $\ell_e/4$, $\ell_e/2$, and $3\ell_e/4$. This second barycentric subdivision has four equal subedges and is preserved, possibly in reverse order, by every automorphism that preserves edge lengths. The new vertices represent original vertices, incidences, and original edges, while new edges join consecutive types. Thus the action has no edge inversions and the quotient is a finite one-dimensional simplicial, hence polytopal, complex. Loops become cycles of four edges, parallel edges retain distinct interior vertices, and an original inversion exchanges the first and fourth subedges and the second and third.

The subdivision changes only the cell structure; the metric and measure are unchanged. An $H^1$ function on $I_e$ corresponds to a continuous collection of $H^1$ functions on its four subedges, with
\[
\int_{I_e}|u'_e|^2\,ds =\sum_{j=1}^4\int_{I_{e,j}}|u'_{e,j}|^2\,ds.
\]
Hence the standard Kirchhoff form and its domain are unchanged. At an inserted vertex of degree two, the Kirchhoff condition is derivative transmission, so the operator is unchanged. The group action is also unchanged, preserving properness, cocompactness, and the growth degree $D$; new edge lengths lie between $\ell_-/4$ and $\ell_+/4$.

The result is a locally chainable one-dimensional Euclidean complex with a finite polytopal quotient, one-dimensional maximal cells, and ellipticity constant one. The degree and edge length bounds give the required incidence, separation, and solid angle bounds in \cite[Assumptions~1.10]{PivarskiSaloffCoste2008}. Therefore \cite[Theorem~3.20]{PivarskiSaloffCoste2008}, with $p=2$, gives a constant $C_{\mathrm P}>0$ such that, for every $F\in W^{1,2}(\Gamma)$,
\[
\int_{B(x,r)}|F-F_{B(x,r)}|^2\,d\mu \le C_{\mathrm P}r^2 \int_{B(x,r)}|F'|^2\,d\mu, \qquad x\in\Gamma,\quad r>0.
\]

To extend the inequality to the local form domain, let $h\in\mathcal D_{\mathrm{loc}}(\mathcal E)$, fix $x\in\Gamma$ and $r>0$, and choose the compactly supported Lipschitz cutoff
\[
\chi(y):=\max\{0,1-\operatorname{dist}(y,B(x,r))\}.
\]
Properness of $\Gamma$ makes $\chi$ compactly supported. By the definition of the local form domain, there is $g\in\mathcal D(\mathcal E)$ that agrees with $h$ on a neighborhood of $\operatorname{supp}\chi$. The Lipschitz multiplier property then gives $\chi h=\chi g\in W^{1,2}(\Gamma)$. Since $\chi h=h$ and $(\chi h)'=h'$ almost everywhere on $B(x,r)$, applying the preceding inequality to $\chi h$ yields
\[
\int_{B(x,r)}|h-h_{B(x,r)}|^2\,d\mu \le C_{\mathrm P}r^2 \int_{B(x,r)}|h'|^2\,d\mu.
\]
Thus Assumption~\ref{Ass1.3}(ii) holds with $\Lambda_{\mathrm P}=1$. Together with the preceding volume estimates, this proves all parts of Assumption~\ref{Ass1.3}.
\end{proof}

\begin{proposition}
\label{Prop2.11}
Every generalized star graph with the standard Kirchhoff Laplacian satisfies Assumption~\ref{Ass1.3} with effective dimension $D=1$.
\end{proposition}

\begin{proof}
Let $N$ be the sum of the number of finite edges in the core and the number of rays. The graph is connected, locally finite, and complete. A ball meets each edge in a set of length at most $2r$, while an infinite simple path starting at its center contributes length $r$. Hence
\[
r\le \mu(B(x,r))\le2Nr, \qquad x\in\Gamma,\quad r>0.
\]
This estimate gives global volume doubling and Assumption~\ref{Ass1.3}(iii) with $D=1$. For $h\in\mathcal D_{\mathrm{loc}}(\mathcal E)$ and $y,z\in B(x,r)$, choose geodesics in $B(x,r)$ from $x$ to $y$ and from $x$ to $z$. The Cauchy--Schwarz inequality gives
\[
|h(y)-h(z)|^2 \le4r\int_{B(x,r)}|h'|^2\,d\mu.
\]
Using the variance identity and the upper volume bound, we obtain
\[
\int_{B(x,r)}|h-h_{B(x,r)}|^2\,d\mu \le2r\mu(B(x,r))\int_{B(x,r)}|h'|^2\,d\mu \le4Nr^2\int_{B(x,r)}|h'|^2\,d\mu.
\]
Hence the global scale-invariant Poincar\'e inequality holds with $\Lambda_{\mathrm P}=1$. See also \cite[Section~5.1]{HaeselerHK} for the corresponding model on metric graphs.
\end{proof}

\begin{lemma}\label{Lem2.12}
Under Assumption~\ref{Ass1.3}, the standard Kirchhoff semigroup has a continuous, positive, symmetric heat kernel satisfying the pointwise assumptions in Definition~\ref{Def2.4}. The corresponding heat equation satisfies the global parabolic Harnack inequality, and there are constants $c_{1},c_{2},c_{3},c_{4}>0$ such that
\begin{equation}\label{eq2.1}
\frac{c_{1}}{\mu\big(B(x,\sqrt{t})\big)} \exp\Big(-c_{2}\frac{d(x,y)^{2}}{t}\Big) \le p(t,x,y) \le\frac{c_{3}}{\mu\big(B(x,\sqrt{t})\big)} \exp\Big(-c_{4}\frac{d(x,y)^{2}}{t}\Big)
\end{equation}
for all $t>0$ and all $x,y\in\Gamma$.
\end{lemma}

\begin{proof}
For the standard form, the intrinsic metric agrees with the path metric; see \cite[Proposition~1.1]{HaeselerHK}. The form is regular and strongly local, and the intrinsic metric is complete. The global volume doubling condition and the global scale-invariant Poincar\'e inequality therefore place the graph in the setting of strongly local Dirichlet spaces. To match the dilation convention in \cite{Sturm1996}, fix a ball $B(x,r)$ and cover it by balls of radius $\rho=r/(10\Lambda_{\mathrm P})$, using a maximal $\rho$-separated set of centers in $B(x,r)$. Doubling bounds the number of balls and compares their measures with $\mu(B(x,r))$. Connect each center to $x$ by a geodesic in $B(x,r)$, subdivided into steps of length at most $\rho$. Apply Assumption~\ref{Ass1.3}(ii) to balls of radius $3\rho$ along these chains. Their dilations lie in $B(x,2r)$. Comparing averages on consecutive balls and summing the local inequalities yields
\[
\int_{B(x,r)}|h-h_{B(x,r)}|^2\,d\mu \le C r^2\int_{B(x,2r)}|h'|^2\,d\mu,
\]
where $C$ depends only on the doubling and Poincar\'e constants and on $\Lambda_{\mathrm P}$. Thus the Poincar\'e hypothesis in \cite[Section~2]{Sturm1996} holds. Theorem~3.5 there gives the global parabolic Harnack inequality. Proposition~3.1 and Section~4A give a jointly continuous heat kernel, and Corollaries~4.2 and~4.10 give the global upper and lower Gaussian bounds. The upper bound has the form in \eqref{eq2.1} after the volume comparison and absorption of the polynomial factor described in the remarks preceding Corollary~4.2. The corresponding formulation for metric graphs at a fixed spatial scale appears in \cite[Theorem~4.2 and Proposition~4.13]{HaeselerHK}. Since the doubling and Poincar\'e constants are uniform over all radii, the global theorem yields \eqref{eq2.1} for every $t>0$.
\end{proof}

\begin{lemma}\label{Lem2.13}
Under Assumption~\ref{Ass1.3}, there exists $H_{0}\ge1$ such that
\begin{equation}\label{eq2.2}
p(q,x,y)\le H_{0}p(r,x,y), \qquad 0<q\le r\le2q.
\end{equation}
Consequently, for every $\Lambda\ge2$,
\begin{equation}\label{eq2.3}
p(q,x,y)\le H_{0}^{N}p(r,x,y), \qquad q\le r\le\Lambda q, \quad N=\lceil\log_{2}\Lambda\rceil.
\end{equation}
\end{lemma}

\begin{proof}
It suffices to prove \eqref{eq2.2}; the case $r=q$ is immediate. We use the following standard normalization of the global parabolic Harnack inequality: for a nonnegative caloric function on $(a,a+4R^2)\times B(y,2R)$, its supremum on
\[
(a+R^2,a+2R^2)\times B(y,R)
\]
is bounded by a fixed multiple of its infimum on
\[
(a+3R^2,a+4R^2)\times B(y,R).
\]
Set $\delta=r-q$, $R^{2}=\delta/2$, and $a=q-3\delta/4$. Since $r\le2q$, one has $a\ge q/4>0$; also, $q$ and $r$ are the time midpoints of the two displayed subcylinders. By Lemma~\ref{Lem2.12}, for fixed $x$ the jointly continuous function $(\theta,z)\mapsto p(\theta,x,z)$ is a nonnegative weak caloric function on every cylinder contained in $(0,\infty)\times\Gamma$. Applying the global parabolic Harnack inequality at the common spatial point $y$ proves \eqref{eq2.2}. Chaining dyadic time intervals proves \eqref{eq2.3}.
\end{proof}

\begin{proposition}
\label{Prop2.14}
Under Assumption~\ref{Ass1.3}, there are constants $C_{U},T_{U}>0$ such that
\begin{equation}\label{eq2.4}
\|e^{t\Delta_{\Gamma}}g\|_{L^{\infty}(\Gamma)} \le C_{U}t^{-D/2}\|g\|_{L^{1}(\Gamma)}, \qquad t\ge T_{U}.
\end{equation}
For every $0\le u_{0}\in L^{1}(\Gamma)$ with $u_{0}\not\equiv0$, there exist $x_{0}\in\Gamma$ and $c_{0},T_{L}>0$ such that
\begin{equation}\label{eq2.5}
(e^{2t\Delta_{\Gamma}}u_{0})(x_{0}) \ge c_{0}t^{-D/2}, \qquad t\ge T_{L}.
\end{equation}
Finally, there are $\kappa>0$ and $T_{R}>0$ such that
\begin{equation}\label{eq2.6}
p(2t-s,x,y)\ge \kappa\left(\frac{s}{t}\right)^{D/2}p(s,x,y), \qquad t\ge s\ge T_{R},\quad x,y\in\Gamma.
\end{equation}
\end{proposition}

\begin{proof}
The upper Gaussian estimate and the lower bound in Assumption~\ref{Ass1.3}(iii) give
\[
p(t,x,y)\le(c_{3}/v_{-})t^{-D/2}, \qquad t\ge R_{0}^{2},
\]
which proves \eqref{eq2.4} by integration.

For the lower estimate, fix $x_{0}\in\Gamma$. Since $\Gamma=\bigcup_{n\ge1}B(x_{0},n)$, a nonzero nonnegative $u_{0}\in L^{1}(\Gamma)$ satisfies
\[
m_{R}:=\int_{B(x_{0},R)}u_{0}\,d\mu>0
\]
for some $R>0$. The lower Gaussian estimate at time $2t$ and the upper bound in Assumption~\ref{Ass1.3}(iii) yield, for all sufficiently large $t$,
\[
\begin{aligned}
(e^{2t\Delta_{\Gamma}}u_{0})(x_{0}) &\ge \frac{c_{1}}{\mu(B(x_{0},\sqrt{2t}))} e^{-c_{2}R^{2}/(2t)}m_{R}\\
&\ge \frac{c_{1}m_{R}}{v_{+}2^{D/2}}e^{-c_{2}/2}t^{-D/2}.
\end{aligned}
\]
This proves \eqref{eq2.5}.

For the relative comparison, put
\[
\Lambda=\max\{2,c_{2}/c_{4}\}, \qquad N=\lceil\log_{2}\Lambda\rceil,
\]
and fix $t\ge s\ge\max\{1,R_{0}^{2}\}$. Write $\tau=2t-s$. If $\tau<\Lambda s$, Lemma~\ref{Lem2.13} gives
\[
p(\tau,x,y)\ge H_{0}^{-N}p(s,x,y) \ge H_{0}^{-N}\left(\frac{s}{t}\right)^{D/2}p(s,x,y).
\]
If $\tau\ge\Lambda s$, then $c_{2}/\tau\le c_{4}/s$, so the exponential factor in the lower Gaussian bound at time $\tau$ dominates the corresponding factor in the upper bound at time $s$. Dividing the two bounds in \eqref{eq2.1} and using Assumption~\ref{Ass1.3}(iii), we obtain
\[
\begin{aligned}
p(\tau,x,y) &\ge\frac{c_{1}}{c_{3}} \frac{\mu(B(x,\sqrt{s}))}{\mu(B(x,\sqrt{\tau}))}p(s,x,y)\\
&\ge\frac{c_{1}}{c_{3}}\frac{v_{-}}{v_{+}} \left(\frac{s}{\tau}\right)^{D/2}p(s,x,y)\\
&\ge\frac{c_{1}}{c_{3}}\frac{v_{-}}{v_{+}}2^{-D/2} \left(\frac{s}{t}\right)^{D/2}p(s,x,y).
\end{aligned}
\]
Thus \eqref{eq2.6} holds with $T_{R}=\max\{1,R_{0}^{2}\}$ and
\[
\kappa=\min\left\{H_{0}^{-N}, \frac{c_{1}}{c_{3}}\frac{v_{-}}{v_{+}}2^{-D/2}\right\}.
\]
This completes the proof.
\end{proof}

\subsection{Metric graphs with exponential decay of the heat semigroup}

The exponential estimate \eqref{eq1.4} follows either from a pointwise bound for the heat kernel or from a spectral gap combined with an ultracontractive estimate at one fixed time.

\begin{definition}\label{Def2.15}
Let $\Gamma$ be a metric graph with a Laplacian $\Delta_\Gamma$ as in Definition~\ref{Def2.2}. The bottom of the spectrum of $-\Delta_{\Gamma}$ is
\[
\lambda_{0}:=\inf\sigma(-\Delta_{\Gamma})\in[0,\infty).
\]
We say that $(\Gamma,\Delta_{\Gamma})$ has a \emph{spectral gap} if $\lambda_{0}>0$.
\end{definition}

A pointwise bound with exponential decay for the heat kernel immediately implies \eqref{eq1.4}.

\begin{lemma}\label{Lem2.16}
Let $\Gamma$ be a metric graph with a Laplacian $\Delta_\Gamma$ as in Definition~\ref{Def2.2}. Assume that the semigroup admits a nonnegative measurable integral kernel $p(t,x,y)$, and that there exist constants $\omega>0$, $C_{*}>0$, and $t_{0}\ge1$ such that
\[
p(t,x,y)\le C_{*}e^{-\omega t}, \qquad t\ge t_{0},\quad\text{for almost every }x,y\in\Gamma.
\]
Then
\begin{equation}\label{eq2.7}
\|e^{t\Delta_{\Gamma}}w\|_{L^{\infty}(\Gamma)} \le C_{*}e^{-\omega t}\|w\|_{L^{1}(\Gamma)}, \qquad t\ge t_{0},\ w\in L^{1}(\Gamma).
\end{equation}
\end{lemma}

\begin{proof}
Let $w\in L^{1}(\Gamma)$ and $t\ge t_{0}$. By the kernel representation and the assumed bound on $p(t,x,y)$,
\[
|e^{t\Delta_{\Gamma}}w(x)| \le \int_{\Gamma}p(t,x,y)|w(y)|\,d\mu(y) \le C_{*}e^{-\omega t}\|w\|_{L^{1}(\Gamma)}
\]
for almost every $x\in\Gamma$. Taking the essential supremum over $x$ proves \eqref{eq2.7}. In particular, \eqref{eq1.4} holds with $T_E=t_0$.
\end{proof}

\begin{proposition}\label{Prop2.17}
Assume that the semigroup is symmetric on $L^{2}(\Gamma)$, $\lambda_{0}=\inf\sigma(-\Delta_{\Gamma})>0$, and, for some $t_{0}>0$,
\[
M_{0}:=\|e^{t_{0}\Delta_{\Gamma}}\|_{L^{1}\to L^{\infty}}<\infty.
\]
Then
\begin{equation}\label{eq2.8}
\|e^{t\Delta_{\Gamma}}\|_{L^{1}\to L^{\infty}} \le M_{0}e^{\lambda_{0}t_{0}}e^{-\lambda_{0}t}, \qquad t\ge t_{0}.
\end{equation}
Thus \eqref{eq1.4} holds with $\omega=\lambda_{0}$, $C_*=M_0e^{\lambda_0t_0}$, and $T_E=\max\{1,t_0\}$.
\end{proposition}

\begin{proof}
For $g\in L^{1}(\Gamma)\cap L^{2}(\Gamma)$, symmetry and the semigroup property give
\[
\|e^{(t_{0}/2)\Delta_{\Gamma}}g\|_{2}^{2} =\langle e^{t_{0}\Delta_{\Gamma}}g,g\rangle \le M_{0}\|g\|_{1}^{2}.
\]
Hence
\[
\|e^{(t_0/2)\Delta_\Gamma}g\|_2 \le M_0^{1/2}\|g\|_1, \qquad g\in L^1(\Gamma)\cap L^2(\Gamma).
\]
Since $L^1(\Gamma)\cap L^2(\Gamma)$ is dense in $L^1(\Gamma)$, this estimate extends $e^{(t_0/2)\Delta_\Gamma}$ uniquely to a bounded operator from $L^1(\Gamma)$ to $L^2(\Gamma)$, with norm at most $M_0^{1/2}$. This extension agrees with the given realization of the semigroup on $L^1$: approximate $g\in L^1(\Gamma)$ by $g_n\in L^1(\Gamma)\cap L^2(\Gamma)$. Then contractivity on $L^1$ gives convergence to $e^{(t_0/2)\Delta_\Gamma}g$ in $L^1$, while the displayed estimate gives convergence to the extension in $L^2$; a subsequence identifies the two limits almost everywhere. By duality and symmetry on $L^2(\Gamma)$,
\[
\|e^{(t_0/2)\Delta_\Gamma}\|_{L^2\to L^\infty} \le M_0^{1/2}.
\]
The spectral theorem gives $\|e^{r\Delta_{\Gamma}}\|_{2\to2}\le e^{-\lambda_{0}r}$. Factoring the semigroup at times $t_{0}/2,t-t_{0},t_{0}/2$ proves \eqref{eq2.8}.
\end{proof}

A positive Cheeger constant implies a positive spectral bottom for an infinite standard Kirchhoff graph under \cite[Hypotheses~2.1--2.3]{KostenkoNicolussi2019}: the graph is infinite, connected, locally finite, and simple; all edge lengths are finite, positive, and uniformly bounded above; and vertices of degree two are suppressed. Let $\widetilde\Gamma$ range over finite connected metric subgraphs. In the case without Dirichlet boundary conditions considered below, define the boundary and its weighted size by
\[
\begin{aligned}
\partial_{\Gamma}\widetilde\Gamma &:=\{v\in\mathbb V(\widetilde\Gamma): \deg_{\widetilde\Gamma}(v)<\deg_{\Gamma}(v)\},\\
\deg(\partial_{\Gamma}\widetilde\Gamma) &:=\sum_{v\in\partial_{\Gamma}\widetilde\Gamma} \deg_{\widetilde\Gamma}(v).
\end{aligned}
\]
With the boundary convention of \cite[Definition~3.2]{KostenkoNicolussi2019}, the corresponding Cheeger constant is
\[
\alpha(\Gamma)=\inf_{\widetilde\Gamma} \frac{\deg(\partial_\Gamma\widetilde\Gamma)} {\mu(\widetilde\Gamma)}.
\]
Combining the Cheeger inequality $\lambda_0\ge\alpha(\Gamma)^2/4$ from \cite[Theorem~3.4]{KostenkoNicolussi2019} with an estimate from $L^{1}$ to $L^{\infty}$ at one fixed time and applying Proposition~\ref{Prop2.17} gives \eqref{eq1.4}.

\begin{example}\label{Ex2.18}
Let $\Gamma$ be a compact metric graph consisting of finitely many edges of finite length joined at finitely many vertices. Let $V_{D}\subset\mathbb{V}(\Gamma)$ be a nonempty set of vertices and consider the Dirichlet Laplacian $\Delta_{\Gamma}^{D}$, acting as the second derivative along each edge, with Kirchhoff conditions at vertices in $\mathbb V(\Gamma)\setminus V_D$ and Dirichlet conditions $u=0$ at vertices in $V_D$.

The operator $-\Delta_{\Gamma}^{D}$ has compact resolvent and purely discrete spectrum
\[
0<\lambda_{0}\le \lambda_{1}\le \lambda_{2}\le\cdots, \qquad \lambda_{n}\to\infty.
\]
Thus $\lambda_{0}>0$ is the first Dirichlet eigenvalue, so $(\Gamma,\Delta_{\Gamma}^{D})$ has a spectral gap. The associated heat kernel admits an eigenfunction expansion, from which one obtains a pointwise bound
\[
p^{D}(t,x,y)\le C e^{-\lambda_{0}t}, \qquad t\ge1,\ x,y\in\Gamma,
\]
for some constant $C>0$. Consequently, Lemma~\ref{Lem2.16} yields \eqref{eq1.4} in this setting.

Figure~\ref{Fig2.3} shows two compact metric graphs with Dirichlet boundary conditions. The left panel has two Dirichlet vertices, while the right panel is a finite star graph with Dirichlet conditions at its outer vertices.

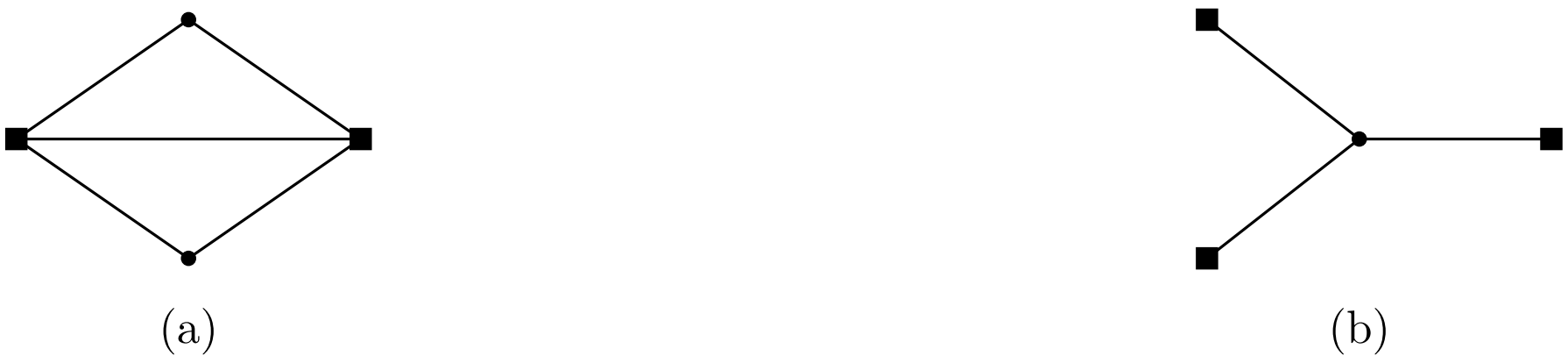
\begin{figure}[htbp]
\centering
\begin{minipage}{0.48\textwidth}
\centering
\begin{tikzpicture}[line width=0.6pt,line cap=round,
  dirichlet/.style={rectangle,draw,fill=black,minimum size=4.2pt,
    inner sep=0pt}]
\path[use as bounding box] (-2,-1.65) rectangle (2,1.1);
\coordinate (A) at (-1.30,0);
\coordinate (B) at (0,0.90);
\coordinate (C) at (1.30,0);
\coordinate (D) at (0,-0.90);
\draw (A)--(B)--(C)--(D)--cycle;
\draw (A)--(C);
\foreach \v in {B,D}{\fill (\v) circle (1.65pt);}
\foreach \v in {A,C}{\node[dirichlet] at (\v) {};}
\node[font=\small] at (0,-1.45) {(a)};
\end{tikzpicture}
\end{minipage}\hfill
\begin{minipage}{0.48\textwidth}
\centering
\begin{tikzpicture}[line width=0.6pt,line cap=round,
  dirichlet/.style={rectangle,draw,fill=black,minimum size=4.2pt,
    inner sep=0pt}]
\path[use as bounding box] (-2,-1.65) rectangle (2,1.1);
\coordinate (O) at (0,0);
\coordinate (A) at (1.45,0);
\coordinate (B) at (-1.15,0.90);
\coordinate (C) at (-1.15,-0.90);
\foreach \v in {A,B,C}{\draw (O)--(\v);}
\fill (O) circle (1.65pt);
\foreach \v in {A,B,C}{\node[dirichlet] at (\v) {};}
\node[font=\small] at (0,-1.45) {(b)};
\end{tikzpicture}
\end{minipage}
\caption{Two compact metric graphs with nonempty Dirichlet vertex sets: (a) a cycle with a diagonal; (b) a finite star graph with three edges. Squares denote Dirichlet vertices and circles Kirchhoff vertices. In both cases, $\lambda_0>0$.}
\label{Fig2.3}
\end{figure}

\end{example}

\begin{example}\label{Ex2.19}
Let $\Gamma$ be a regular metric tree: start from a root vertex $o$, attach to it $b\ge3$ edges of length $1$, and inductively attach $b-1$ new edges of length $1$ at each vertex other than the root. Equip $\Gamma$ with the standard Kirchhoff Laplacian $\Delta_{\Gamma}$.

The vertex degree is uniformly bounded: $\deg(o)=b$ and $\deg(v)=b$ for all other vertices. Since all edges have length $1$, $\Gamma$ has bounded geometry. The volume of balls grows exponentially:
\[
\mu\big(B(o,r)\big)\asymp e^{cr} \qquad\text{as }r\to\infty,
\]
for some $c>0$ depending on $b$. The graph satisfies \cite[Hypotheses~2.1--2.3]{KostenkoNicolussi2019}, and \cite[Example~8.3]{KostenkoNicolussi2019} gives
\[
\alpha(\Gamma)=\frac{b-2}{b-1}>0.
\]
Thus
\[
\lambda_{0}\ge \frac14\left(\frac{b-2}{b-1}\right)^2>0.
\]
In addition, \cite[Theorem~2.6]{HaeselerHK} gives $p(t,x,y)\le Ct^{-1/2}$, so the required bound from $L^{1}$ to $L^{\infty}$ at a fixed time is finite. Proposition~\ref{Prop2.17} then gives an estimate of the form \eqref{eq1.4}. Thus regular metric trees are noncompact examples covered by Theorem~\ref{Thm1.6}. Figure~\ref{Fig2.4} shows a portion of the regular tree with $b=3$. Each outer vertex has two further branches, indicated by dashed segments; all vertices carry Kirchhoff conditions.

\begin{figure}[htbp]
\centering
\begin{tikzpicture}[line width=0.6pt,line cap=round,
  continuation/.style={dash pattern=on 1.8pt off 2pt}]
\coordinate (O) at (0,0);
\node[above=4pt,font=\small] at (O) {$o$};
\foreach \i/\x in {1/-2.35,2/0,3/2.35}{
  \coordinate (A\i) at (\x,-1.05);
  \draw (O)--(A\i);
  \foreach \j/\dx in {1/-0.65,2/0.65}{
    \coordinate (B\i\j) at ({\x+\dx},-2.10);
    \draw (A\i)--(B\i\j);
    \foreach \ddx in {-0.27,0.27}{
      \draw[continuation] (B\i\j)--({\x+\dx+\ddx},-2.85);}
    \fill (B\i\j) circle (1.5pt);
  }
  \fill (A\i) circle (1.5pt);
}
\fill (O) circle (1.7pt);
\end{tikzpicture}
\caption{A schematic portion of the infinite regular metric tree with $b=3$. Every vertex has degree $3$, and every metric edge has length $1$. Dashed branches indicate continuation; the drawing is not to scale.}
\label{Fig2.4}
\end{figure}
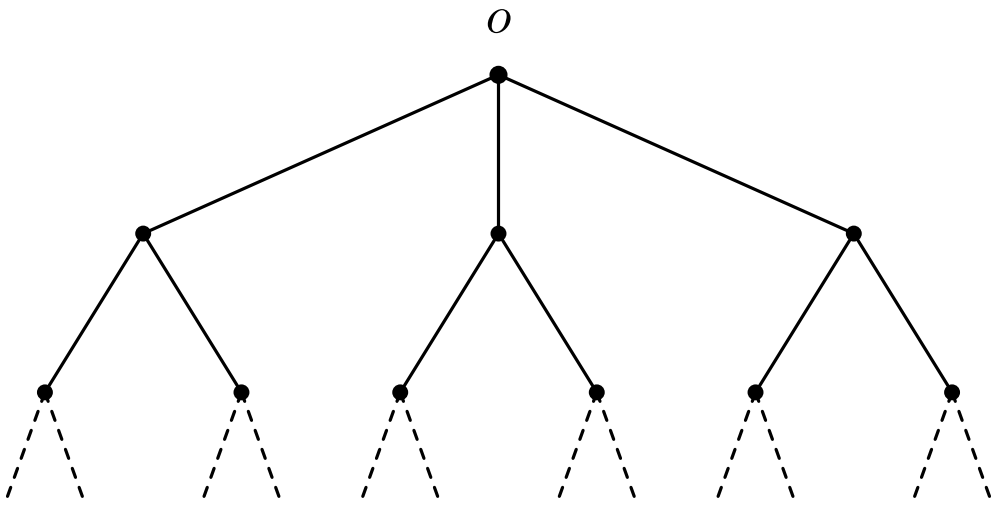

\end{example}

\FloatBarrier
\subsection{Mild solutions and an Osgood lemma}

\begin{definition}\label{Def2.20}
Let $T\in(0,\infty]$ and let $u_{0}\in L^{1}(\Gamma)\cap L^{\infty}(\Gamma)$, $u_{0}\ge0$. A nonnegative measurable function $u:(0,T)\times\Gamma\to[0,\infty)$ is called a \emph{mild solution} of \eqref{eq1.1} on $[0,T)$ if
\[
u\in C\big([0,T);L^{1}(\Gamma)\big) \cap L^{\infty}_{\mathrm{loc}}\big([0,T);L^{\infty}(\Gamma)\big)
\]
and if, for every $t\in(0,T)$, the following identity holds in $L^{1}(\Gamma)$:
\begin{equation}\label{eq2.9}
u(t)=e^{t\Delta_{\Gamma}}u_{0} +\int_{0}^{t}e^{(t-s)\Delta_{\Gamma}} \big(\varphi(s)f(u(s))\big)\,ds.
\end{equation}
The time integral is a Bochner integral in $L^{1}(\Gamma)$. If $T=\infty$, the solution is called \emph{global}.
\end{definition}

We henceforth use the canonical representative supplied by \eqref{eq2.9}; then $u(t)\in L^{1}(\Gamma)\cap L^{\infty}(\Gamma)$ at every time in its interval of existence.

Since the heat semigroup is positive and $f$ is nondecreasing, the Duhamel map
\[
(\mathcal{T}u)(t) :=e^{t\Delta_{\Gamma}}u_{0} +\int_{0}^{t}e^{(t-s)\Delta_{\Gamma}}\big(\varphi(s)f(u(s))\big)\,ds
\]
is order preserving on nonnegative functions.

The next lemma collects the properties of $f$ and $f_m$ used below.

\begin{lemma}\label{Lem2.21}
Under Assumption~\ref{Ass1.1}(i), the function $f$ is nondecreasing on $[0,\infty)$, and the quotient $f(v)/v$ is nondecreasing on $(0,\infty)$. The function $f$ is locally Lipschitz on $[0,\infty)$; specifically, for every $M>0$,
\begin{equation}\label{eq2.10}
|f(y)-f(x)|\le\frac{f(2M)}{M}|y-x|, \qquad x,y\in[0,M].
\end{equation}
The minorant $f_m$ is measurable and nondecreasing, $f_m(1)=1$, and $f_m(v)\ge v$ for $v\ge1$. Moreover,
\[
f(\alpha v)\ge f(\alpha)f_m(v), \qquad \alpha\in(0,1),\quad v\ge0.
\]
\end{lemma}

\begin{proof}
For $0<x<y$, convexity and $f(0)=0$ give $f(x)\le(x/y)f(y)$, proving quotient monotonicity. If $0\le x<y\le M$, monotonicity of secant slopes gives
\[
0\le\frac{f(y)-f(x)}{y-x} \le\frac{f(2M)-f(y)}{2M-y} \le\frac{f(2M)}{M},
\]
which proves \eqref{eq2.10}. Each function $v\mapsto f(\alpha v)/f(\alpha)$ is nondecreasing, so its infimum $f_m$ is nondecreasing and hence measurable. Directly from the definition, $f_m(1)=1$ and $f(\alpha v)\ge f(\alpha)f_m(v)$. For $v\ge1$, quotient monotonicity gives
\[
\frac{f(\alpha v)}{f(\alpha)} =v\,\frac{f(\alpha v)/(\alpha v)}{f(\alpha)/\alpha}\ge v.
\]
Taking the infimum over $\alpha\in(0,1)$ gives $f_m(v)\ge v$ and completes the proof.
\end{proof}

The scalar reduction uses the following Jensen and Osgood estimates.

\begin{lemma}\label{Lem2.22}
Let $P$ be a positive integral operator with nonnegative kernel $k(x,y)$, and let $x\in\Gamma$ satisfy
\[
\int_{\Gamma}k(x,y)\,d\mu(y)\le1.
\]
If $f:[0,\infty)\to[0,\infty)$ is convex and $f(0)=0$, then for every nonnegative measurable function $g$ for which both sides are finite,
\[
P(f(g))(x)\ge f(Pg(x)).
\]
\end{lemma}

\begin{proof}
Fix $x\in\Gamma$ and set
\[
m(x):=\int_{\Gamma}k(x,y)\,d\mu(y)\le1.
\]
Adjoin a point $\partial\notin\Gamma$, assign it mass $1-m(x)$, and extend $g$ by $g(\partial)=0$. Jensen's inequality for the resulting probability measure gives
\[
\int_{\Gamma}f(g(y))k(x,y)\,d\mu(y) \ge f\Big(\int_{\Gamma}g(y)k(x,y)\,d\mu(y)\Big),
\]
because $f(0)=0$.
\end{proof}

\begin{lemma}\label{Lem2.23}
Let $f$ and $\varphi$ satisfy Assumption~\ref{Ass1.1}(i), and let $f_{m}$ be the minorant of $f$. Fix $\varepsilon>0$ and $T\ge0$. Let $Y:[T,\infty)\to[\varepsilon,\infty)$ be locally absolutely continuous and suppose that
\begin{equation}\label{eq2.11}
\frac{Y'(t)}{f_{m}\big(Y(t)/\varepsilon\big)} \ge a(t) \quad\text{for almost every }t\ge T,
\end{equation}
where $a\in L^{1}_{\mathrm{loc}}([T,\infty))$ is nonnegative. Then, for every $t\ge T$,
\begin{equation}\label{eq2.12}
\int_{Y(T)/\varepsilon}^{Y(t)/\varepsilon}\frac{ds}{f_{m}(s)} \ge \frac{1}{\varepsilon}\int_{T}^{t}a(\tau)\,d\tau.
\end{equation}
In particular, if Assumption~\ref{Ass1.1}(ii) also holds and
\[
\int_T^\infty a(\tau)\,d\tau=\infty,
\]
then no finite-valued function $Y\in AC_{\mathrm{loc}}([T,\infty))$ satisfying \eqref{eq2.11} exists on all of $[T,\infty)$.
\end{lemma}

\begin{proof}
Fix $t\ge T$, put $r(\tau)=Y(\tau)/\varepsilon$, and define
\[
G(\rho)=\int_{1}^{\rho}\frac{ds}{f_m(s)}, \qquad \rho\ge1.
\]
On $[T,t]$, the function $r$ is absolutely continuous. By Lemma~\ref{Lem2.21}, $f_m\ge1$ on $[1,\infty)$, so $G$ is locally Lipschitz. The monotone function $f_m$ has at most countably many discontinuities, and $G'(\rho)=1/f_m(\rho)$ at every continuity point of $f_m$. For each point of discontinuity $\rho$ of $f_m$, one has $r'=0$ almost everywhere on the level set $\{\tau:r(\tau)=\rho\}$. The chain rule on $[T,t]$ therefore gives
\[
G(r(t))-G(r(T)) =\frac1\varepsilon\int_T^t \frac{Y'(\tau)}{f_m(Y(\tau)/\varepsilon)}\,d\tau.
\]
Inequality \eqref{eq2.12} follows from \eqref{eq2.11}.

If Assumption~\ref{Ass1.1}(ii) holds and $\int_T^\infty a(\tau)\,d\tau=\infty$, choose $t>T$ so large that
\[
\frac1\varepsilon\int_T^t a(\tau)\,d\tau > \int_{Y(T)/\varepsilon}^{\infty}\frac{ds}{f_m(s)}.
\]
The integral on the right is finite by \eqref{eq1.2}, whereas the left side of \eqref{eq2.12} is bounded above by that integral. This is a contradiction.
\end{proof}

\begin{lemma}\label{Lem2.24}
Let $a<b$, and suppose
\[
G\in L^{1}((a,b);L^{1}(\Gamma)), \qquad \int_a^b\|G(s)\|_{L^{\infty}(\Gamma)}\,ds<\infty.
\]
Then, for $a\le t\le b$,
\[
(\mathcal VG)(t):=\int_a^t e^{(t-s)\Delta_{\Gamma}}G(s)\,ds
\]
belongs to $L^{1}(\Gamma)\cap L^{\infty}(\Gamma)$, and
\begin{align}
\|(\mathcal VG)(t)\|_{L^{1}} &\le\int_a^t\|G(s)\|_{L^{1}}\,ds,
\label{eq2.13}\\
\|(\mathcal VG)(t)\|_{L^{\infty}} &\le\int_a^t\|G(s)\|_{L^{\infty}}\,ds.
\label{eq2.14}
\end{align}
The map also satisfies $\mathcal VG\in C([a,b];L^{1}(\Gamma))$.
\end{lemma}

\begin{proof}
The integrand is strongly measurable in $L^{1}$ by approximation with simple functions and strong continuity of the semigroup on $L^{1}$. Contractivity gives \eqref{eq2.13}. To prove \eqref{eq2.14}, pair the Bochner integral in $L^{1}$ with $\eta\in L^{1}(\Gamma)\cap L^{\infty}(\Gamma)$. Since both $G(s)$ and $\eta$ belong to $L^{2}(\Gamma)$, symmetry on $L^{2}$ and contractivity on $L^{1}$ give
\[
\begin{aligned}
\big|\langle e^{(t-s)\Delta_{\Gamma}}G(s),\eta\rangle\big| &=\big|\langle G(s),e^{(t-s)\Delta_{\Gamma}}\eta\rangle\big|\\
&\le \|G(s)\|_{L^{\infty}}\|\eta\|_{L^{1}}.
\end{aligned}
\]
Integrating in $s$ gives
\[
|\langle\mathcal VG(t),\eta\rangle| \le\|\eta\|_{L^{1}} \int_a^t\|G(s)\|_{L^{\infty}}\,ds.
\]
The $\sigma$-finiteness of $\mu$ and the dual characterization of the norm in $L^{\infty}$ give \eqref{eq2.14}. Finally, for $h>0$,
\[
\begin{aligned}
\mathcal VG(t+h)-\mathcal VG(t) &=(e^{h\Delta_{\Gamma}}-I)\mathcal VG(t)\\
&\quad+\int_t^{t+h}e^{(t+h-s)\Delta_{\Gamma}}G(s)\,ds.
\end{aligned}
\]
The first term tends to zero in $L^{1}$ by strong continuity and the second by absolute continuity of the Bochner integral. Left continuity is analogous.
\end{proof}

\begin{theorem}\label{Thm2.25}
Suppose that the standing semigroup assumptions and Assumption~\ref{Ass1.1}(i) hold. For every $0\le u_{0}\in L^{1}(\Gamma)\cap L^{\infty}(\Gamma)$, there exist a unique maximal time $T_{\max}=T_{\max}(u_{0})\in(0,\infty]$ and a unique nonnegative mild solution
\[
u\in C([0,T_{\max});L^{1}(\Gamma)) \cap L^{\infty}_{\mathrm{loc}} ([0,T_{\max});L^{\infty}(\Gamma)).
\]
Let $u$ and $v$ be the maximal solutions with initial data $u_0$ and $v_0$, respectively. Fix
\[
0<T<\min\{T_{\max}(u_0),T_{\max}(v_0)\}.
\]
Set
\[
M_T :=1+\max\left\{ \|u\|_{L^\infty((0,T)\times\Gamma)}, \|v\|_{L^\infty((0,T)\times\Gamma)} \right\}, \qquad L_T:=\frac{f(2M_T)}{M_T}.
\]
Then, for $p\in\{1,\infty\}$ and $0\le t\le T$,
\[
\|u(t)-v(t)\|_{L^p(\Gamma)} \le \exp\left(L_T\int_0^t\varphi(s)\,ds\right) \|u_0-v_0\|_{L^p(\Gamma)}.
\]
If $0\le u_{0}\le v_{0}$ almost everywhere, their maximal solutions satisfy
\[
u(t)\le v(t)
\]
for $0\le t<\min\{T_{\max}(u_{0}),T_{\max}(v_{0})\}$. Finally,
\begin{equation}\label{eq2.15}
T_{\max}=\infty \quad\text{or}\quad \lim_{t\uparrow T_{\max}} \|u(t)\|_{L^{\infty}(\Gamma)}=\infty.
\end{equation}
\end{theorem}

\begin{proof}
We first construct a local solution from an arbitrary initial time $a\ge0$. Let $0\le v_{0}\in L^{1}(\Gamma)\cap L^{\infty}(\Gamma)$ and put
\[
\mathcal X_{a,b} =C([a,b];L^{1}(\Gamma)) \cap L^{\infty}((a,b)\times\Gamma),
\]
with its sum norm. This intersection is a Banach space. Set
\[
A=\|v_{0}\|_{\infty},\quad B=\|v_{0}\|_{1},\quad R=2A+1,\quad N=2B+1,
\]
and let $L_{R}$ be a Lipschitz constant of $f$ on $[0,R]$. Since $f(0)=0$,
\begin{equation}\label{eq2.16}
0\le f(r)\le L_{R}r,\qquad 0\le r\le R.
\end{equation}
Choose $b-a>0$ so small that
\[
Q:=L_{R}\int_a^b\varphi(s)\,ds<\frac12.
\]

Let $\mathcal B_{R,N}$ be the set of nonnegative functions $v\in\mathcal X_{a,b}$ satisfying
\[
\esssup_{a<s<b}\|v(s)\|_{\infty}\le R, \qquad \sup_{a\le s\le b}\|v(s)\|_{1}\le N.
\]
The set $\mathcal B_{R,N}$ is closed in $\mathcal X_{a,b}$ and hence is complete with the induced metric. Define
\[
(\mathcal Tv)(t)=e^{(t-a)\Delta_{\Gamma}}v_{0} +\int_a^t e^{(t-s)\Delta_{\Gamma}} \big(\varphi(s)f(v(s))\big)\,ds.
\]
By \eqref{eq2.16} and Lemma~\ref{Lem2.24}, $\mathcal T$ maps $\mathcal B_{R,N}$ into itself:
\[
\sup_t\|\mathcal Tv(t)\|_1\le B+QN<N, \qquad \esssup_t\|\mathcal Tv(t)\|_{\infty}\le A+QR<R.
\]
For $v,w\in\mathcal B_{R,N}$, the Lipschitz estimate gives
\[
\|\mathcal Tv-\mathcal Tw\|_{\mathcal X_{a,b}} \le Q\|v-w\|_{\mathcal X_{a,b}}.
\]
The contraction principle yields a local nonnegative mild solution.

Let $u$ and $v$ be two solutions on a common compact time interval $[0,T]$, and define $M_T$ and $L_T$ as above. Subtracting their mild identities and using contractivity on $L^1$, the $L^\infty$ estimate \eqref{eq2.14}, and Lemma~\ref{Lem2.21}, we obtain, for $p\in\{1,\infty\}$,
\[
\|u(t)-v(t)\|_{L^p} \le \|u_0-v_0\|_{L^p} +L_T\int_0^t\varphi(s) \|u(s)-v(s)\|_{L^p}\,ds.
\]
Gronwall's inequality proves the continuous dependence estimate in the statement and, when $u_0=v_0$, uniqueness.

Since $f$ is nondecreasing, the contraction map is order preserving. Picard iteration preserves the order on a sufficiently short interval. Repeating the argument over a finite partition of any compact common existence interval proves comparison.

The local construction can be restarted at every time $a$, and uniqueness identifies solutions on overlaps. Their union gives a unique maximal solution. If $\|u(s)\|_{\infty}\le M$ on a compact interval, then \eqref{eq2.16}, contractivity on $L^{1}$, and Gronwall give
\[
\|u(t)\|_{1}\le\|u_{0}\|_{1} \exp\left(L_{M}\int_0^t\varphi(s)\,ds\right).
\]
Hence boundedness in $L^{\infty}$ controls the norm in $L^{1}$ on finite time intervals.

Suppose now that $T_{\max}<\infty$ but the second alternative in \eqref{eq2.15} fails. There are $M<\infty$ and $t_n\uparrow T_{\max}$ with $\|u(t_n)\|_{\infty}\le M$. Put $R=2M+1$ and choose a Lipschitz constant $L_R$. Absolute continuity of the integral of $\varphi$ gives $\delta>0$ such that
\[
L_R\int_{T_{\max}-\delta}^{T_{\max}+\delta} \varphi(s)\,ds<\frac12.
\]
For all large $n$, the contraction construction restarts from $u(t_n)$ on $[t_n,T_{\max}+\delta]$. The contraction ball may have an $L^{1}$ radius depending on $\|u(t_n)\|_1$, whereas the time interval depends only on the displayed $L^{\infty}$ bound. Uniqueness then extends $u$ beyond $T_{\max}$, a contradiction. This proves \eqref{eq2.15}.
\end{proof}

\section{An abstract criterion based on the heat semigroup}\label{Sec3}

The following proposition obtains a global minimal solution by monotone iteration below a supersolution constructed from the linear heat evolution.

\begin{proposition}
\label{Prop3.1}
Let $(\Gamma,\Delta_{\Gamma})$ satisfy the standing semigroup assumptions. Assume
\[
0\le\varphi\in L^{1}_{\mathrm{loc}}([0,\infty)),
\]
and let $f:[0,\infty)\to[0,\infty)$ be finite and continuous, with $f(0)=0$, $f(v)>0$ for $v>0$, and $v\mapsto f(v)/v$ nondecreasing on $(0,\infty)$. Let $0\le w\in L^{1}(\Gamma)\cap L^{\infty}(\Gamma)$ be nonzero, and set
\[
B(t):=\|e^{t\Delta_{\Gamma}}w\|_{L^{\infty}(\Gamma)}, \qquad F(t):=\int_{0}^{t}\varphi(s)\frac{f(B(s))}{B(s)}\,ds.
\]
Assume that
\[
F_{\infty}:=\int_{0}^{\infty}\varphi(s)\frac{f(B(s))}{B(s)}\,ds<\infty.
\]
For every $\lambda>0$ satisfying $\lambda e^{F_{\infty}}\le1$ and every initial datum $u_{0}\in L^{1}(\Gamma)\cap L^{\infty}(\Gamma)$ satisfying $0\le u_{0}\le \lambda w$, the Cauchy problem \eqref{eq1.1} admits a global nonnegative mild solution $u$ satisfying
\begin{equation}\label{eq3.1}
0\le u(t,x)\le \lambda e^{F(t)}e^{t\Delta_{\Gamma}}w(x), \qquad t>0,\ \text{for almost every }x\in\Gamma.
\end{equation}
This solution is minimal among all nonnegative mild solutions with datum $u_{0}$.
\end{proposition}

\begin{proof}
The quotient assumption and $f(0)=0$ imply that $f$ is nondecreasing. Since $0\ne w\in L^{1}(\Gamma)\cap L^{\infty}(\Gamma)\subset L^{2}(\Gamma)$, the self-adjoint semigroup is injective on $L^{2}$ by the spectral theorem. Hence $B(t)>0$ for every $t\ge0$. The function $B$ is nonincreasing by the semigroup property and contractivity on $L^{\infty}$, and is therefore measurable. The integrand defining $F$ belongs to $L^{1}_{\mathrm{loc}}([0,\infty))$. Hence $F$ is locally absolutely continuous and
\begin{equation}\label{eq3.2}
F'(s)=\varphi(s)\frac{f(B(s))}{B(s)} \qquad\text{for almost every }s>0.
\end{equation}
Choose $\lambda>0$ satisfying
\begin{equation}\label{eq3.3}
\lambda e^{F_{\infty}}\le1.
\end{equation}
For an initial datum $u_{0}$ with $0\le u_{0}\le \lambda w$, define
\[
U(t,x):=\lambda e^{F(t)}e^{t\Delta_{\Gamma}}w(x).
\]
Since $F$ is nondecreasing and \eqref{eq3.3} holds, we have
\[
0\le U(t,x)\le e^{t\Delta_{\Gamma}}w(x)\le B(t) \qquad\text{for every }t>0\text{ and almost every }x\in\Gamma.
\]
Monotonicity of $v\mapsto f(v)/v$ gives
\begin{equation}\label{eq3.4}
f(U(t,x)) \le \frac{f(B(t))}{B(t)}\,U(t,x) \qquad\text{for every }t>0\text{ and almost every }x\in\Gamma.
\end{equation}
By contractivity of the semigroup on $L^{1}$,
\begin{equation}\label{eq3.5}
\|U(t)\|_{L^{1}(\Gamma)} \le \lambda e^{F_{\infty}}\|w\|_{L^{1}(\Gamma)} \qquad\text{for all }t>0.
\end{equation}

By the absolute continuity of $F$,
\[
e^{F(t)}=1+\int_{0}^{t}F'(s)e^{F(s)}\,ds.
\]
Using this identity and the semigroup property, we obtain
\[
\begin{aligned}
U(t) &=\lambda e^{F(t)}e^{t\Delta_{\Gamma}}w\\
&=\lambda e^{t\Delta_{\Gamma}}w +\lambda\int_{0}^{t}F'(s)e^{F(s)}e^{t\Delta_{\Gamma}}w\,ds\\
&=\lambda e^{t\Delta_{\Gamma}}w +\int_{0}^{t}e^{(t-s)\Delta_{\Gamma}}\big(F'(s)U(s)\big)\,ds.
\end{aligned}
\]
Since $u_{0}\le \lambda w$, positivity of the semigroup gives
\[
e^{t\Delta_{\Gamma}}u_{0}\le \lambda e^{t\Delta_{\Gamma}}w.
\]
Using this, \eqref{eq3.2}, and \eqref{eq3.4}, we obtain
\[
\begin{aligned}
U(t) &\ge e^{t\Delta_{\Gamma}}u_{0} +\int_{0}^{t}e^{(t-s)\Delta_{\Gamma}} \Big(\varphi(s)\frac{f(B(s))}{B(s)}U(s)\Big)\,ds\\
&\ge e^{t\Delta_{\Gamma}}u_{0} +\int_{0}^{t}e^{(t-s)\Delta_{\Gamma}} \big(\varphi(s)f(U(s))\big)\,ds.
\end{aligned}
\]
Thus $U$ is a global supersolution of the mild equation.

Define the monotone iteration below $U$ by
\[
u^{(0)}(t,x):=0,
\]
and for $n\ge0$,
\[
u^{(n+1)}(t) :=e^{t\Delta_{\Gamma}}u_{0} +\int_{0}^{t}e^{(t-s)\Delta_{\Gamma}} \big(\varphi(s)f(u^{(n)}(s))\big)\,ds.
\]
Fix $T>0$, and put
\[
M_{T}:=\lambda e^{F(T)}\|w\|_{L^{\infty}(\Gamma)}<\infty.
\]
Then $0\le U(t,x)\le M_T$ for $0<t\le T$ and almost every $x\in\Gamma$. By continuity of $f$ on $[0,M_{T}]$ and the monotonicity of $f(v)/v$, there exists $C_{T}>0$ such that
\[
f(\xi)\le C_{T}\xi, \qquad 0\le \xi\le M_{T}.
\]
By \eqref{eq3.5},
\[
\|f(U(s))\|_{L^{1}(\Gamma)} \le C_{T}\|U(s)\|_{L^{1}(\Gamma)} \le C_{T}\lambda e^{F_{\infty}}\|w\|_{L^{1}(\Gamma)} \qquad\text{for }0\le s\le T.
\]
In addition,
\[
\int_0^T\varphi(s)\|f(U(s))\|_{L^{\infty}}\,ds \le C_T\|w\|_{L^{\infty}} \int_0^T\varphi(s)\,ds<\infty.
\]
Thus every iterate is well defined on $[0,T]$ with values in $L^{1}(\Gamma)$. Since $f$ is nondecreasing and the Duhamel map is order preserving, induction gives
\[
0\le u^{(n)}(t,x)\le u^{(n+1)}(t,x)\le U(t,x)
\]
for every $n\ge0$, every $t>0$, and almost every $x\in\Gamma$.

Set $u(t,x):=\lim_{n\to\infty}u^{(n)}(t,x)$. Since $0\le u^{(n)}(t)\le U(t)\in L^{1}(\Gamma)$, monotone convergence gives
\[
u^{(n)}(t)\to u(t) \qquad\text{in }L^{1}(\Gamma)\text{ for every }t>0.
\]
For $0\le s\le T$,
\[
0\le f(u^{(n)}(s,x))\le f(U(s,x))\le C_{T}U(s,x) \qquad\text{for almost every }x\in\Gamma,
\]
so dominated convergence yields
\[
f(u^{(n)}(s))\to f(u(s)) \qquad\text{in }L^{1}(\Gamma)\text{ for almost every }s\in(0,T).
\]
Since $\varphi\in L^{1}(0,T)$ and $\sup_{0<s<T}\|U(s)\|_{L^{1}}<\infty$, dominated convergence in time further gives
\[
\begin{aligned}
&\int_{0}^{t}\Big\|e^{(t-s)\Delta_{\Gamma}} \big(\varphi(s)(f(u^{(n)}(s))-f(u(s)))\big)\Big\|_{L^{1}(\Gamma)}ds \\
&\qquad\le \int_{0}^{t}\varphi(s)\|f(u^{(n)}(s))-f(u(s))\|_{L^{1}(\Gamma)}ds \to0
\end{aligned}
\]
for every $t\in(0,T]$. Passing to the limit in the iteration formula, we obtain
\[
u(t) =e^{t\Delta_{\Gamma}}u_{0} +\int_{0}^{t}e^{(t-s)\Delta_{\Gamma}} \big(\varphi(s)f(u(s))\big)\,ds
\]
in $L^{1}(\Gamma)$ for every $t\in(0,T]$. Since $T>0$ is arbitrary, this identity holds for all $t>0$.

Fix $T>0$ and set
\[
\Phi(s):=\varphi(s)f(u(s)),\qquad 0\le s\le T.
\]
The preceding estimates give $\Phi\in L^{1}((0,T);L^{1}(\Gamma))$ and $\int_0^T\|\Phi(s)\|_{L^{\infty}}\,ds<\infty$. Lemma~\ref{Lem2.24} therefore yields continuity of the Duhamel term in $L^{1}(\Gamma)$, while strong continuity yields continuity of $e^{t\Delta_\Gamma}u_0$. Since $T$ is arbitrary, $u\in C([0,\infty);L^{1}(\Gamma))$. The pointwise bound $u\le U$ and the estimate $U(t,x)\le \lambda e^{F_{\infty}}\|w\|_{L^{\infty}(\Gamma)}$ imply that $u\in L^{\infty}_{\mathrm{loc}}([0,\infty);L^{\infty}(\Gamma))$. Therefore $u$ is a global mild solution in the sense of Definition~\ref{Def2.20}. The bound \eqref{eq3.1} follows from $u\le U$.

Finally, let $v$ be any other nonnegative mild solution with the same datum. Since $u^{(0)}=0\le v$, induction using the iteration formula gives $u^{(n)}\le v$ on every common compact time interval. Passing to the monotone limit yields $u\le v$, which proves minimality.
\end{proof}

Proposition~\ref{Prop3.1} gives a minimal solution in the class of Definition~\ref{Def2.20} under continuity of $f$ and monotonicity of $f(v)/v$ on $(0,\infty)$. Under Assumption~\ref{Ass1.1}(i), Theorem~\ref{Thm2.25} also gives uniqueness in this class.

\begin{proposition}\label{Prop3.2}
Suppose that the standing semigroup assumptions and Assumption~\ref{Ass1.1}(i) hold. Let $h:[1,\infty)\to(0,\infty)$ be nonincreasing, and assume that there are constants $C>0$ and $T_0\ge1$ such that
\[
\|e^{t\Delta_\Gamma}g\|_{L^\infty(\Gamma)} \le C h(t)\|g\|_{L^1(\Gamma)}, \qquad t\ge T_0,\quad g\in L^1(\Gamma).
\]
If, for some $\varepsilon>0$,
\[
\int_1^\infty \varphi(t)h(t)^{-1} f\bigl(\varepsilon h(t)\bigr)\,dt<\infty,
\]
then there exist a nonzero $0\le w_\varepsilon\in L^1(\Gamma)\cap L^\infty(\Gamma)$ and $\lambda_\varepsilon>0$ such that every $0\le u_0\le\lambda_\varepsilon w_\varepsilon$ generates a unique global nonnegative mild solution of \eqref{eq1.1}.
\end{proposition}

\begin{proof}
Fix a nonzero $0\le\psi\in L^1(\Gamma)\cap L^\infty(\Gamma)$, and set
\[
a_\varepsilon= \min\left\{\frac{\varepsilon}{\|\psi\|_{L^\infty}}, \frac{\varepsilon}{C\|\psi\|_{L^1}}\right\}, \qquad w_\varepsilon=a_\varepsilon\psi, \qquad B_\varepsilon(t)= \|e^{t\Delta_\Gamma}w_\varepsilon\|_{L^\infty}.
\]
Injectivity of the self-adjoint semigroup on $L^2$ gives $B_\varepsilon(t)>0$. Contractivity and the assumed upper estimate give
\[
B_\varepsilon(t)\le\varepsilon\quad(t\ge0), \qquad B_\varepsilon(t)\le\varepsilon h(t)\quad(t\ge T_0).
\]
Since $v\mapsto f(v)/v$ is nondecreasing,
\[
\begin{aligned}
F_\infty &:=\int_0^\infty\varphi(t) \frac{f(B_\varepsilon(t))}{B_\varepsilon(t)}\,dt\\
&\le\frac{f(\varepsilon)}{\varepsilon} \int_0^{T_0}\varphi(t)\,dt +\frac1\varepsilon\int_{T_0}^\infty \varphi(t)h(t)^{-1}f\bigl(\varepsilon h(t)\bigr)\,dt<\infty.
\end{aligned}
\]
Proposition~\ref{Prop3.1}, with $\lambda_\varepsilon=e^{-F_\infty}>0$, supplies a global mild solution for every $0\le u_0\le\lambda_\varepsilon w_\varepsilon$. It is unique by Theorem~\ref{Thm2.25}.
\end{proof}

\begin{proof}[Proof of Theorem~\ref{Thm1.4}(i)]
Apply Proposition~\ref{Prop3.2} with $h(t)=t^{-D/2}$, $C=C_U$, and $T_0=\max\{1,T_U\}$.
\end{proof}

\begin{proof}[Proof of Theorem~\ref{Thm1.6}]
Apply Proposition~\ref{Prop3.2} with $h(t)=e^{-\omega t}$, $C=C_*$, and $T_0=T_E$ to obtain the first assertion. Under \eqref{eq1.6} and \eqref{eq1.7}, choose $0<\varepsilon\le\delta_0$. For $t\ge1$,
\[
e^{\omega t}f\bigl(\varepsilon e^{-\omega t}\bigr) \le C_p\varepsilon^p e^{-(p-1)\omega t}.
\]
Multiplication by $\varphi(t)$ and integration show that \eqref{eq1.5} holds, so the first assertion applies. When $\varphi\equiv1$ and $f(v)=v^p$, condition~\eqref{eq1.7} holds for every $p>1$.
\end{proof}

\section{Proof of the sharp polynomial criterion}\label{Sec4}

Fix $D>0$, and assume the polynomial upper estimate \eqref{eq1.3}. Proposition~\ref{Prop3.2} gives global existence when $I_D(\varepsilon)<\infty$ for some $\varepsilon>0$. The lower estimate and relative kernel comparison give the converse through the following scalar reduction.

\begin{lemma}\label{Lem4.1}
Let $D>0$. Suppose that the standing semigroup assumptions, the kernel assumptions in Definition~\ref{Def2.4}, and the relative comparison~\eqref{eq2.6} hold. Suppose also that Assumption~\ref{Ass1.1}(i) holds and that $u$ is a global nonnegative mild solution with a nonzero datum $u_{0}\in L^{1}(\Gamma)\cap L^{\infty}(\Gamma)$ for which the lower estimate~\eqref{eq2.5} holds. Then there exist $T,\varepsilon_{0}>0$ and a function $\gamma\in AC_{\mathrm{loc}}([T,\infty))$ satisfying $\gamma(t)\ge\varepsilon_0$ for $t\ge T$ and
\begin{equation}\label{eq4.1}
\frac{\gamma'(t)} {f_m(\gamma(t)/\varepsilon_{0})} \ge\kappa t^{D/2}\varphi(t) f(\varepsilon_{0}t^{-D/2})
\end{equation}
for almost every $t\ge T$, where $\kappa$ is the constant in \eqref{eq2.6}.
\end{lemma}

\begin{proof}
Choose $x_{0}$, $c_{0}>0$, and $T_L>0$ as in \eqref{eq2.5}, and set $T=\max\{1,T_L,T_R\}$. Define
\[
z(t):=(e^{t\Delta_{\Gamma}}u(t))(x_{0}), \qquad Y(t):=t^{D/2}z(t),\qquad t\ge T.
\]
The compatible kernel and its sub-Markovian mass bound give
\[
0\le z(t)\le\|u(t)\|_{L^{\infty}(\Gamma)}<\infty.
\]
Applying $e^{t\Delta_{\Gamma}}$ to the mild formula, using the semigroup property and Tonelli's theorem, yields
\[
\begin{aligned}
z(t) &=(e^{2t\Delta_{\Gamma}}u_{0})(x_{0})+\int_{0}^{t}\varphi(s) e^{(2t-s)\Delta_{\Gamma}}(f(u(s)))(x_{0})\,ds.
\end{aligned}
\]
Dropping the nonnegative contribution from $s\in(0,T)$ and using \eqref{eq2.5} and \eqref{eq2.6}, we obtain
\[
\begin{aligned}
z(t)&\ge c_{0}t^{-D/2} +\kappa t^{-D/2}\int_T^t s^{D/2}\varphi(s) e^{s\Delta_{\Gamma}}(f(u(s)))(x_{0})\,ds.
\end{aligned}
\]
By Jensen's inequality for sub-Markovian kernels (Lemma~\ref{Lem2.22}),
\[
e^{s\Delta_{\Gamma}}(f(u(s)))(x_{0}) \ge f(e^{s\Delta_{\Gamma}}u(s)(x_{0}))=f(z(s)).
\]
Consequently,
\begin{equation}\label{eq4.2}
Y(t)\ge c_{0}+\kappa\int_T^t s^{D/2}\varphi(s)f(s^{-D/2}Y(s))\,ds.
\end{equation}
Set
\[
\gamma(t)=c_{0}+\kappa\int_T^t s^{D/2}\varphi(s)f(s^{-D/2}Y(s))\,ds.
\]
The integrand is measurable, and \eqref{eq4.2} shows that its integral is finite on every compact subinterval of $[T,\infty)$, because $Y(t)<\infty$. Hence $\gamma$ is locally absolutely continuous. Since $Y(t)\ge\gamma(t)\ge c_{0}$, monotonicity of $f$ gives
\[
\gamma'(t)\ge\kappa t^{D/2}\varphi(t) f(t^{-D/2}\gamma(t))
\]
for almost every $t\ge T$. Choose $0<\varepsilon_{0}<\min\{c_{0},T^{D/2}\}$. Then $0<\varepsilon_{0}t^{-D/2}<1$, and Lemma~\ref{Lem2.21} gives
\[
f(t^{-D/2}\gamma(t)) \ge f(\varepsilon_{0}t^{-D/2}) f_m\left(\frac{\gamma(t)}{\varepsilon_{0}}\right).
\]
This proves \eqref{eq4.1}.
\end{proof}

\begin{proof}[Proof of Theorem~\ref{Thm1.4}(ii)]
Under Assumption~\ref{Ass1.3}, Lemma~\ref{Lem2.12} provides the kernel of Definition~\ref{Def2.4}, and Proposition~\ref{Prop2.14} gives \eqref{eq1.3}, the lower estimate \eqref{eq2.5} for every nonzero nonnegative datum, and the relative comparison \eqref{eq2.6}. By Theorem~\ref{Thm2.25}, assertions (b) and (c) in Theorem~\ref{Thm1.4}(ii) are equivalent. If (a) fails, Theorem~\ref{Thm1.4}(i) yields nonzero global solutions; hence (b) implies (a).

Assume (a), and suppose that a nonzero datum has a global mild solution. Lemma~\ref{Lem4.1} gives $T,\varepsilon_0$ and $\gamma$ satisfying \eqref{eq4.1}. Apply Lemma~\ref{Lem2.23} with $a(t)=\kappa t^{D/2}\varphi(t)f(\varepsilon_0t^{-D/2})$. Since $\varphi\in L^1_{\mathrm{loc}}$, (a) gives $\int_T^\infty a(t)\,dt=\infty$. Together with \eqref{eq1.2}, this contradicts Lemma~\ref{Lem2.23}. Hence (b) holds.

The argument uses Assumption~\ref{Ass1.3} only through the kernel of Definition~\ref{Def2.4}, \eqref{eq1.3}, \eqref{eq2.5} and \eqref{eq2.6}.
\end{proof}

\section*{Acknowledgments}
Z. Yang is supported by the China Scholarship Council and the National Natural Science Foundation of China (12301145, 12561020, 12261107) and the Yunnan Fundamental Research Projects (202401AU070123, 202601AT070048). M. Ruzhansky is also supported by EPSRC Grant UKRI3645, FWO Senior Research Grant G022821N and the Methusalem programme of the Ghent University Special Research Fund (Grant No. 01M01021). B. T.Torebek is supported by the Science Committee of the Ministry of Science and Higher Education of the Republic of Kazakhstan (Grant No. BR31714735).

\medskip
{\bf AI Declaration:} The authors used GPT-6 (OpenAI) to assist with literature searches and English language editing and to generate the figures presented in this manuscript. All mathematical arguments and proofs in the final manuscript were written and checked by the authors, who take full responsibility for its content.

\medskip
{\bf Data availability:} Data sharing is not applicable to this article as no new data were created or analyzed in this study.

\medskip
{\bf Conflict of interest:} The authors declare that they have no conflict of interest.

\bigskip
{\small
\noindent Michael Ruzhansky\\
Department of Mathematics: Analysis, Logic and Discrete Mathematics, Ghent University, Belgium\\
School of Mathematical Sciences, Queen Mary University of London, United Kingdom\\
Email: \texttt{michael.ruzhansky@ugent.be}\par
\medskip
\noindent Berikbol T. Torebek\\
Institute of Mathematics and Mathematical Modeling, Almaty, Kazakhstan\\ SDU University, Kaskelen, Kazakhstan\\
Email: \texttt{torebek@math.kz}\par
\medskip
\noindent Zhipeng Yang\\
Department of Mathematics, Yunnan Key Laboratory of Modern Analytical Mathematics and Applications, Yunnan Normal University, China\\
Department of Mathematics: Analysis, Logic and Discrete Mathematics, Ghent University, Belgium\\
Email: \texttt{yangzhipeng326@163.com}\par
}

\end{document}